\documentclass{article}
\usepackage{graphicx}
\usepackage{authblk}
\usepackage{cite}

\usepackage{tikz}
\usetikzlibrary{arrows,shapes,matrix,
                decorations.pathmorphing,
                shapes.geometric,calc}

\usepackage{graphicx}
\usepackage{float}

\usepackage[colorlinks]{hyperref}

\usepackage{xcolor}

\usepackage{amsmath}
\usepackage{amssymb}
\usepackage{amsthm}

\usepackage{cleveref}

\newtheorem{theorem}{Theorem}
\newtheorem{lemma}[theorem]{Lemma}
\newtheorem{corollary}[theorem]{Corollary}
\newtheorem{proposition}[theorem]{Proposition}

\tikzstyle{arc}=[->,shorten <=3pt, shorten >=3pt,
                 >=stealth, line width=1.1pt]
\tikzstyle{edge}=[shorten <=2pt, shorten >=2pt,
                  >=stealth, line width=1.1pt]
\tikzstyle{blackV}=[circle, fill=black, draw,
                         minimum size=5pt,
                         inner sep=0pt, outer sep=0pt]
\tikzstyle{vertex}=[circle, fill=white, draw,
                    minimum size=5pt,
                    inner sep=0pt, outer sep=0pt]

\title{Adjusted Interval Digraphs and the Dichotomy of List Homomorphisms
}

\author{Pavol~Hell\thanks{pavol@sfu.ca; support from NSERC Canada gratefully acknowledged}}
\affil{School of Computing Science,
          Simon Fraser University, Burnaby, B.C., Canada V5A1S6}

\begin{document}

\date{}

\maketitle

\begin{abstract}
There are many generalizations of interval graphs to the world of reflexive digraphs. However, it is the adjusted 
interval digraphs that best mirror the appealing features of interval graphs including geometric representation,
matrix and ordering characterizations, and forbidden substructure characterizations. As the right analogue of 
undirected interval graphs, they were also expected to correspond precisely to the tractable cases of the
list homomorphism problem. Nevertheless, this remained only a conjecture. We prove this conjecture via
a new structural characterization of adjustable interval digraphs, by the absence of a digraph analogue 
of asteroidal triples. Using this characterization, the conjecture follows from existing proofs; we also offer 
a short direct proof. Finally, we add another characterization of adjustable interval digraphs, analogous to
the clique enumeration characterization of interval graphs.
\end{abstract}

\section{Introduction}

Interval graphs are a central topic in graph theory and its applications \cite{gol,terry}. They enjoy several elegant 
characterizations, important applications and efficient recognition algorithms \cite{booth,corneil,habib}. Classical 
extensions to digraphs \cite{sen-west} enjoyed only some of these appealing features. A more useful generalization 
of interval graphs was proposed in \cite{adjENDM,adj}: the adjusted interval digraphs. A digraph $H$ is an {\em 
adjusted interval digraph} if there are two families of real intervals $I_v=[x_v,y_v], J_v=[x_v,z_v], v \in V(H)$ such 
that $uv \in E(H)$ if and only if $I_v \cap J_v \neq \emptyset$. When all $y_v = z_v$, the adjusted interval digraph
is just an interval graph. In \cite{adj} we proved the following structural characterization of adjusted interval digraphs.
(Invertible pairs are defined below the theorem.)

\begin{theorem}\label{old}
A reflexive digraph $H$ is an adjusted interval digraph if and only if it does not contain an invertible pair. 
\end{theorem}

A digraph $H$ is {\em reflexive} if the adjacency relation $E(H)$ is reflexive, i.e., if each vertex has a loop.
Similarly, a digraph is {\em symmetric} if the adjacency relation $E(H)$ is symmetric.
We only consider reflexive digraphs in this paper, so a digraph $H$ always means a reflexive digraph.

For a digraph $H$, we denote by $U(H)$ the {\em underlying graph} of $H$, which has an edge $uv$ whenever 
$uv \in E(H)$ or $vu \in E(H)$. We say that $u$ is a {\em neighbour} of $v$ in $H$, and that $u, v$ are {\em adjacent} 
in $H$, if $uv$ is an edge of $U(H)$. If $u, v$ are adjacent in $H$, the pair $uv$ is a {\em forward edge} if $uv \in E(H)$, 
a {\em backward edge} if $vu \in E(H)$, and a {\em double edge} if both $uv, vu \in E(H)$. Note that a loop is both a forward 
edge and a backward edge. An edge which is not double will also be called a {\em single edge}.

We define two walks $P = x_0, x_1, \dots, x_n$ and $Q = y_0, y_1, \dots, y_n$ in a digraph $H$ to be {\em congruent}, if they 
have the same pattern of forward and backward edges, i.e., if $x_ix_{i+1}$ is a forward (backward) edge if and only if $y_iy_{i+1}$ 
is a forward (backward) edge, respectively. If $P$ and $Q$ as above are congruent walks, we say that $P$ {\em avoids} $Q$, 
if there is no edge $x_iy_{i+1}$ in the same direction (forward or backward) as $x_ix_{i+1}$. When we say that one walk avoids
another one, we automatically assume the walks are congruent. Note that a loop may be considered a forward or a backward
edge as needed.

An {\em invertible pair} in $H$ is a pair of distinct vertices $u, v$ in $H$ such that

\begin{enumerate}
\item
there exist congruent walks $P$ from $u$ to $v$ and $Q$ from $v$ to $u$
such that $P$ avoids $Q$, and
\item
there exist congruent walks $P'$ from $v$ to $u$ and $Q'$ from $u$ to $v$
such that $P'$ avoids $Q'$.
\end{enumerate}

We sometimes also say that $(u,v)$ is an invertible pair in $H^+$, or if $uv$ is an edge of $H$, we say the edge $uv$ is invertible.

Note that it is possible that $P'$ is the reversal of $P$ and $Q'$ is the reversal of $Q$, as long as both $P$ avoids $Q$ and 
$Q$ avoids $P$.

Adjusted interval digraphs are closely related to the study of complexity of finding list homomorphisms. A homomorphism 
$f$ of a digraph $G$ to a digraph $H$ is a mapping $f : V(G) \to V(H)$ such that $uv \in E(G)$ implies $f(u)f(v) \in E(H)$.
Given lists (subsets) $L(v) \subseteq V(H), v \in V(G)$, a list homomorphism of $G$ to $h$ relative to the lists $L$) is a 
homomorphism of $G$ to $H$ such that $f(v) \in L(v)$ for all $v \in V(G)$. The list homomorphism problem LHOM$(H)$
asks whether or not a given digraph $G$ with lists $L$ admits a list homomorphism to a fixed digraph $H$. The complexity 
of the list homomorphism problem LHOM$(H)$ for undirected graphs $H$ has been classified in \cite{fh,fhh,fhh2}. In particular, 
the first of these papers \cite{fh}, for reflexive graphs, classifies the problem LHOM$(H)$ as polynomial time solvable for 
interval graphs and NP-complete for all other reflexive graphs.

For irreflexive graphs, the result \cite{fhh} identifies the bipartite complements of circular edge graphs as the tractable cases.
These graphs have arisen in several other contexts \cite{ueno}. For general graphs, the class of tractable cases of LHOM 
identifies a new and interesting class of graphs with possible loops, the bi-arc graphs \cite{fhh2}. Motivated by these results, 
a complexity dichotomy has been proved for all conservative relational structures \cite{bula}. Since this dichotomy classification
has an algebraic flavour and lacks structural information about the tractable cases, the focus has shifted to generalizing the 
structural results to the case of digraphs. The first to be investigated was again the case of reflexive digraphs, and in this case 
it was shown in \cite{adjENDM,adj} that the problem LHOM$(H)$ is polynomial time solvable when $H$ is an adjusted interval 
digraph, and it was conjectured there that the problem is NP-complete for all other reflexive digraphs. The conjecture was proved 
for undirected graphs in \cite{adj}, yielding a new forbidden structure characterization of interval graphs. (In \cite{adj} there 
were also two other special cases of the conjecture verified.) 

Here we prove the conjecture in full generality, Corollary \ref{dich}.

Interestingly, there is a more general dichotomy proved for all digraphs (these may have a loop or not at each individual
vertex) \cite{phar}. Namely, the problem LHOM$(H)$ is NP-complete if $H$ contains a digraph asteroidal triple (DAT), 
and polynomial-time solvable otherwise. A DAT is a digraph analogue of the concept of asteroidal triples used in the 
characterization of interval graphs by Lekkerkerker and Boland \cite{lb}, but its definition is considerably more technical, 
see below. Therefore, it is of considerable interest to prove the original classification dichotomy conjecture from \cite{adj},
namely, that a reflexive digraph $H$ containing an invertible pair has an NP-complete LHOM$(H)$, and all other reflexive
digraphs are adjusted interval graphs and hence have polynomial time solvable LHOM$(H)$. Since it is known that a 
reflexive digraph without an invertible pair is an adjusted interval digraph and for adjusted interval digraphs the problem
LHOM$(H)$ is polynomial time solvable, it remains to prove the NP-completeness. In view of the above remarks,
it suffices to prove that a digraph $H$ that has an invertible pair also has a DAT. This is our main theorem.

\begin{theorem}\label{main}
If a digraph $H$ has an invertible pair, then it has a digraph asteroidal triple.
\end{theorem}

The intuition for the proof is this: the underlying graph of a DAT-free digraph $H$ is an interval graph, and hence is chordal
(cf. Theorem \ref{chord}).
Therefore it has a clique cutset $C$ which partitions the underlying graph of $H-C$ into components. We use this partition to 
construct a conservative commutative binary polymorphism. This implies $H$ cannot have an invertible pair.
The global polymorphism is constructed by 'sewing together' partial polymorphisms along the clique cutset. This is similar 
in spirit to proving by induction that a chordal graph is perfect - a $k$-clique-free graph is $k$-coloured by combining the 
$k$-colourings of the pieces, consisting of the clique with the individual components, along the common clique.

The dichotomy itself follows from the theorem, see the last section.

\begin{corollary}\label{dich}
The problem LHOM$(H)$ is polynomial-time solvable if $H$ is an adjusted interval digraph, and is NP-complete for all other 
reflexive digraphs.
\end{corollary}

We now recall a useful reformulation of the definitions from \cite{adj}. The {\em pair-digraph} $H^+$ associated with $H$ has
vertices $V(H^+)=\{(u,v) : u \neq v\}$, and edges  $(u,v)(u',v')$, where 
$$ uu', vv' \in E(H) {\rm \hspace{1mm} and \hspace{1mm}} uv' \not\in E(H), {\rm \hspace{1mm} or}$$
$$ u'u, v'v \in E(H) {\rm \hspace{1mm} and \hspace{1mm}} v'u \not\in E(H).$$

An invertible pair $u, v$ in $H$ corresponds to a closed directed walk in $H^+$ which contains both $(u,v)$ and $(v,u)$.

In \cite{adj} we made several observations that will be used here. If $H$ has an invertible pair $(u,v)$, then $(u,v)$ and $(v,u)$ 
belong to the same strong component $C$ of $H^+$; moreover, for any $(x,y)$ in $C$  the reversed pair $(y,x)$ also belongs 
to $C$, i.e., each pair in $C$ is invertible. If $H$ has no invertible pair, then for each strong component $C$ of $H^+$ there 
exists a {\em reversed strong component}  $C^-$ such that $(x,y) \in C$ if and only if $(y,x) \in C^-$. An invertible pair is an 
obstruction to the existence of a conservative commutative polymorphism. In fact, a reflexive digraph $H$ admits a 
conservative commutative polymorphism if and only if it has no invertible pair, cf. the last section (see also \cite{adj,phar}).

A {\em digraph asteroidal triple (DAT)} in a digraph $H$ is a triple of distinct vertices $u, v, w$ and a walk $P(u,s(u))$ from $u$ to a 
suitable vertex $s(u)$, congruent with two walks $P(v,b(u)), P(w,b(u))$ from $v, w$ respectively to a suitable common vertex 
$b(u)$ such that $P(u,s(u))$ avoids both $P(v,b(u))$ and $P(w,b(u))$, and similar walks $P(v,s(v))$ avoiding $P(w,b(v)), P(u,b(v))$, 
and $P(w,s(w))$ avoiding $P(u,b(w)), P(v,b(w))$; moreover, it is required that each of the pairs $(s(u),b(u)),$ $ (s(v),b(v)),$ 
$(s(w),b(w))$ is invertible. We will succinctly refer to a DAT by giving the {\em base triple} $u, v, w$, the three sets of {\em 
separating walks} $P(u,s(u)), P(v,b(u)), P(w,b(u))$; $P(v,s(v)), P(w,b(v)), P(u,b(v))$; and $P(w,s(w)), P(u,b(w)), P(v,b(w))$, 
or if the walks are easy to find, just listing their {\em invertible tips} $(s(u),b(u)), (s(v),b(v)), (s(w),b(w))$. We will always start 
the description by describing the separating walk for each triple first, i.e., the walks $P(x,s(x))$ with $x=u, v, w$.

It is shown in \cite{adj} that a DAT as described above has all pairs $(u,v), (u,w), (v,w),$ $(s(u),b(u)),$ $(s(v),b(v)),$ $(s(w),b(w))$
in one self-coupled strong component of $H^+$.

Note that $H^+$ has {\em skew symmetry}, i.e., if $(u,v)(u',v')$ is an edge of $H^+$, then so is $(v',u')(v,u)$, \cite{adj,phar}.

\section{Small digraphs and longer cycles}

Let $T$ be a reflexive three-cycle $0120$ (with single edges $01, 12, 20$ and loops $00, 11, 22$). This $T$ has a DAT
with the base $0, 1, 2$ in $T$, consisting of the separating walks $00, 12, 22$; $11, 00, 20$; and $20, 01, 11$. To see 
that the tip pairs $(s(0),b(0))=(0,2), (s(1),b(1))=(1,0), (s(2),b(2))=(0,1)$ are invertible, note there is a directed cycle
$(0,1)(0,2)(1,2)(1,0)(2,0)(2,1)(0,1)$ in $H^+$, demonstrating that all its pairs lie in the same strong component of $H^+$.
A {\em valid copy of $T$} in a digraph $H$ means an induced subgraph of $H$ isomorphic to $T$.

For longer cycles it turns out that they all have DATs, regardless of the edge orientations, i.e., a reflexive digraph with an 
underlying chordless cycle longer than three has a DAT.

\begin{theorem}\label{chord}
If $H$ is DAT-free, then $U(H)$ is an interval graph, and hence a chordal graph.
\end{theorem}

\begin{proof}
It is shown in \cite{phar} that an asteroidal triple in $U(H)$ implies a DAT in $H$. This excludes cycles of length at least six in
$U(H)$. For a five-cycle $012340$ in $U(H)$ there is a DAT on base $0, 2, 4$ with walks of length one and two, as follows. To
separate $0$ its walk keeps it at $0$ for two steps, while in the first step $2$ stays at $2$ and then moves to $3$, and $4$ first
moves to $3$ and then stays at $3$. We can depict these three walks separating $0$ by giving the sequences of encountered
vertices -- $000, 224, 433$. Note that in each step only one edge is a non-loop, so its direction can be matched by the other two
vertices by following the appropriate direction on the loop, forward or backward. Similarly, to separate $2$ we hold it at $2$ for 
one step, while $4$ moves to $0$ and $0$ stays fixed at $0$ -- yielding the three walks $22, 00, 40$. Finally, to separate $4$ 
hold it at $4$ for two steps, while $0$ moves to $1$ and then stays there for one more step, and $2$ is fixed at $2$ for one step
and then moves $1$ -- along the walks $444, 011, 221$. All tips are in one self-coupled strong component of $H^+$ because 
they all lie on the directed closed walk $(0,2),(0,3),(1,3),(1,4),(2,4),(2,0),(3,0),(3,1),(4,1),(4,2),(0,2)$.

Finally, for the four-cycle $1230$ in $U(H)$ we have a DAT with the base triple $0, 1, 2$. The separating walks $00, 12, 22$ and 
$22, 10, 00$ of length one always work because there is always only one non-loop edge followed in a step. For the third set of 
separating walks (to separate $1$), we distinguish the edge directions at $3$. If both incident edges are directed to $3$, i.e., if 
edges $23,03$ are present, we have the separating walks $11, 03, 23$ of length one yielding a permutable triple on $0, 1, 2$; 
in fact this is a DAT, since the tip pairs $(0,2), (2,0), (1,3)$ are invertible via the cycle $(1,3)(0,3)(0,2)(3,2)(3,1)(0,1)(0,2)(1,2)(1,3)$
in $H^+$. (Recall that the pair $(0,2)$, being in the same strong component as the invertible pair $(1,3)$, must also be invertible.)
A similar DAT exists if both edges $30$ and $32$ are present. Moreover, the same construction can be applied if some other vertex 
of the four-cycle has two in-edges or two out-edges on the four cycle. Finally, if the four-cycle is a directed four-cycle $01230$ we 
can use the separating walks $111, 033, 223$ of length two, with the first edges backward and the second edges forward, together 
with the separating walks $22, 10, 00$ and $00, 12, 22$ of length one, to obtain a DAT with the base triple $0, 1, 2$. The tips are 
$(1,3), )2,0), (0,2)$ and the are all invertible, because of the directed closed walk $(1,3), (2,3), (2,0), (3,0), (3,1), (0,1), (0,2), (1, 2), (1,3)$.
Thus $U(H)$ contains no induced cycle and no asteroidal triple and hence is an interval graph \cite{lb}.
\end{proof}

There are other small examples we will find useful. Let $R$ be obtained from $T$ by adding the edge $02$ (so $02, 20$ is a double 
edge). There is also a DAT in $R$, as long as at least one of the pairs involved in the single edges $01, 12$ is an invertible pair. (In 
other words, if $(0,1)$ or $(1,2)$ is an invertible pair in $H$.) For example, if $(0,1)$ is invertible then the base triple $0, 1, 2$ has 
the three invertible tips all equal to $(0,1)$ or $(1,0)$, with walks of length one. A {\em valid copy of $R$} in $H$ is an induced 
subgraph of $H$ isomorphic to $R$ in which at least one of the single edges forms an invertible pair. Thus any digraph $H$ 
containing a valid $R$ has a DAT.

We denote by $Q$ the semi-complete digraph on $0, 1, 2, 3$ in which all edges are present except $10, 32$. A {\em valid copy of $Q$}
in a digraph $H$ is an induced subgraph of $H$ isomorphic to $Q$ in which both pairs formed by the single edges lie in the 
same self-coupled strong component of $H^+$. Such $Q$ has a simple DAT with base $0, 1, 2$, with separating paths of length one.

Three more configurations sometimes occur. Let $O$ denote any digraph with vertices $1, 2, 3, 4$ in which $12$ is a single edge, 
$31, 32, 41, 42$ are also edges, while $3$ and $4$ have no edges joining them. (Note that other edges, like $13$ etc, are allowed.)
Let $I$ denote any digraph with vertices $1, 2, 3, 4$ in which $12$ is a single edge, $13, 23, 14, 24$ are also edges, while $3$ and 
$4$ have no edges joining them. A {\em valid copy of $O$ or $I$ in $H$} is a subgraph of $H$ isomorphic to one of the allowed digraphs
$O$, respectively $I$, in which the pair $(1,2)$ is invertible. (By allowed we mean it has the stated edges and doesn't have the stated
non-edges.) It is also true that such $O$ and $I$ have DATs. By symmetry it suffices to find one in $O$. To do that, note that $(3,4)$ 
is also invertible, because it lies in the same self-coupled strong component of $H^+$ as $(1,2)$ (via the walk $(1,2)(3,2)(3,4)(2,4)(2,1)$). 
Thus $2, 3, 4$ form the base triple of a DAT with obvious walks of length one and invertible tips $(2,1), (3,4), (4,3)$.

Finally, let $D$ denote any digraph with vertices $1, 2, 3, 4$ in which $12$ is a single edge, $14, 41,  24, 42$ are also edges, while
$3$ and $4$ have no edges joining them, $1$ and $3$ are adjacent in $U(H)$, and $2$ and $3$ are adjacent in $U(H)$. A {\em valid
copy of $D$} in $H$ is a subgraph isomorphic to one of the allowed versions of $D$ (having the stated edges and no stated non-edges),
in which the non-adjacent pair $3, 4$ is invertible. We show that a valid $D$ also has a DAT. Note first that if $3, 4$ is invertible, then 
so is $1, 2$, since these pairs lie in the same self-coupled strong component of $H^+$, via the walk $(3,4)(1,4)(1,2)(4,2)(4,3)$. We 
also note that if the direction of the edges between $3$ and $1, 2$ is the same, we obtain a valid copy of $O$ or $I$; thus assume 
they are opposites. If $23, 31 \in E(H)$, then we have a copy of $T$. So we may assume $13, 32 \in E(H)$. Now there is a DAT with 
the base triple $1, 2, 3$ and tip pairs $(1,3), (2,3), (3,4)$ and obvious separating walks of length one. The pair $(3,4)$ is invertible by 
assumption, and the other two pairs are invertible because of the walks $(3,4)(3,1)(3,4)$ and $(3,4)(3,2)(3,4)$ in $H^+$.

We emphasize again that by a copy of $T, R, Q$ we mean an induced copy, and for $O, I, D$ we mean a copy that contains the stated 
edges and does not contain the stated non-edges. A valid copy is one which in addition has the stated pairs invertible. We have
proved the following fact.

\begin{lemma} \label{small}
A DAT-free digraph $H$ cannot contain a valid copy of $T, R, Q, O, I,$ or $D$.
\end{lemma}

\section{Proof of the main theorem}

We proceed to prove the theorem, the corollary is proved in the last section.

In order to prove that a DAT-free digraph cannot have an invertible pair, we will show that a DAT-free digraph has a conservative
binary operation that preserves adjacency and is commutative. To state this precisely, let $H$ be a reflexive digraph and $f$ a
homomorphism of the product $H \times H$ to $H$ such that $f(a,b) \in \{a,b\}$ and $f(a,b)=f(b,a)$ for all $a, b \in V(H)$.
Note that this means $f$ is a binary {\em polymorphism}, i.e., that $aa', bb' \in E(H)$ implies $f(a,b)f(a',b') \in E(H)$.

We first observe that if $H$ has a binary conservative commutative polymorphism it cannot have an invertible pair, so proving
the above statement provides the desired contradiction. Indeed, if $P(a,b), P(b,a)$ and $R(b,a), R(a,b)$ witness that $a, b$ is
an invertible pair, then $P(a,b), P(b,a)$ witness that $f(a,b)$ cannot be $a$ and $R(b,a), R(a,b)$ witness that $f(a,b)$ cannot be
$b$.

We will construct a conservative commutative polymorphism $f$ starting with a {\em canonical binary conservative polymorphism} 
$F$ which fails commutativity only on invertible pairs. 

We recall from \cite{adj} that the structure of the strong components of $H^+$ is best viewed on the condensation of $H^+$.
The {\em condensation} of $H^+$ is the digraph obtained from $H^+$ by replacing each strong component by a vertex and a vertex 
corresponding to the component $C_1$ has an edge to a vertex corresponding to the component $C_2 \neq C_1$ exactly when some 
vertex of $C_1$ has an edge to some vertex of $C_2$. The condensation is an acyclic digraph. Each component $C$ has a coupled
component $C^-$ consisting of the reversed pairs in $C$. If $C$ contains an invertible pair, then $C=C^-$ and all pairs in $C$
are invertible. There are no edges between self-coupled components, since skew symmetry would imply there is also a reverse
edge and hence they are the same strong component.

\begin{lemma} \label{canon}
If $P$ is a set of vertices of $H^+$ closed under reachability, then the mapping assigning the first coordinate to pairs in $P$ 
and the second coordinate to the other pairs is a conservative polymorphism of $H$.

If $P$ is a set of vertices of $H^+$ such that no pair $(a,b) \in P$ can reach the reversal $(d,c)$ of any pair $(c,d) \in P$, 
and $H^+$ has no invertible pairs, then there is a conservative commutative polymorphism which assigns the first coordinate
to all pairs of $P$.

Every digraph $H$ has a conservative polymorphism $F$ which is commutative on non-invertible pairs and assigns the second 
argument to each invertible pair. We call $F$ the {\em canonical polymorphism} of $H$.
\end{lemma}

Thus the canonical polymorphism $F$ has $F(a,b)=F(b,a)$ if $a, b$ is non-invertible, and $F(a,b)=b$ if $a, b$ is invertible.

\begin{proof}
The first statement follows from the definition of edges in $H^+$. For a polymorphism assigning the first coordinate for a set 
$D$ of pairs containing $P$ to be commutative, exactly one of $(x,y), (y,x)$ must be in $D$, for every $x \neq y$. Such a set $D$
is constructed by an algorithm similar to one in the proof of Theorem 3.2 in \cite{adj}. (The construction in \cite{adj} is unnecessarily 
complicated for our purposes because it insists that the polymorphism $F$ be transitive which we do not need here, but the method 
is the same.) We start with setting $D$ to be the forward closure of $P$ and place all reversals of pairs in $D$ to a set $D^-$,
removing all pairs in $D$ and $D^-$ from consideration. (These sets are disjoint by skew symmetry.) These initial sets $D, D^-$ 
satisfy the following properties.

\begin{itemize}
\item
$(x,y) \in D$  if and only if  $(y,x) \in D^-$
\item
$(x,y) \in D$  and  $(x,y)(x',y')$  in  $E(H^+)$ implies  $(x',y') \in D$
\item
each strong component of $H^+$ is either entirely in $D$ or entirely in $D^-$ or entirely in $H^+-D-D^-$.
\end{itemize}

The algorithm chooses a sink vertex of the remaining condensation corresponding to a strong component $C$, and places 
all the pairs of $C$ in $D$ and all their reversals in $D^-$, removing the vertices corresponding to $C$ and $C^-$ from the 
remaining condensation.  Since there are no self-coupled strong
components this is well defined and maintains the properties of $D, D^-$ given above. When the remaining condensation 
becomes empty we have a partition into $D$ and $D^-$ and we can define a conservative commutative polymorphism by 
choosing the first coordinate for pairs in $D$ and second coordinate for pairs in $D^-$.

To prove the last statement, we start with all self-coupled components and let $D$ be the union of all components reachable
from a self-coupled component in the condensation, and let $D^-$ consist of the reversal pairs in $D$. Then $D, D^-$ are no longer
necessarily disjoint but their intersection is precisely the union of all self-coupled components. A self-coupled strong component
cannot reach another self-coupled strong component by skew symmetry. We can now continue the algorithm with these sets
$D$ and $D^-$, removing them from the condensation, until the condensation is empty. Then we define $F(x,x)=x$ for all $x$,
$F(x,y)=x$ for $(x,y) \in D-D^-$, and $F(x,y)=y$ for $(x,y) \in D^-$. Note that this last case include the pairs in $D \cap D^-$,
i.e., the invertible pairs, as claimed. It is clear that $F(x,y)=F(y,x)$ if and only if $(x,y)$ is non-invertible.
\end{proof}

We say that $H$ is a {\em minimum counterexample} to Theorem \ref{main} if $H$ is a reflexive DAT-free digraph with an 
invertible pair, and every reflexive DAT-free digraph with fewer vertices has no invertible pair. {\bf For the remainder of the 
paper, we will assume that $H$ is a minimum counterexample; this will not be repeated in the assumptions.} Note that the
minimality ensures that $U(H)$ is a connected graph.

Recall from Theorem \ref{chord} that the underlying graph $U(H)$ of a DAT-free graph $H$ is chordal. This motivates the idea of our 
proof: a non-complete chordal graph has a clique cutset \cite{dirac} which decomposes the graph into components, allowing us to combine
local polymorphisms into a global one. To do this, we will use two special clique cutsets $X$ of $U(H)$ that impose a strong structure 
on the components of $U(H)-X$. This structure will allow us to modify $F$ into a conservative commutative polymorphism on the 
entire digraph $H$, implying the desired contradiction.

We begin by considering a general clique cutset $X$ of $U(H)$. Thus $X$ induces a semi-complete subgraph of $H$; of course, this
semi-complete subgraph is itself DAT-free. We now state some generic properties of the resulting partition of the vertices of $H$ into 
$X$ and the components of $U(H)-X$; later on we add some further properties which depend on the special structure of the 
particular choice of $X$.

\begin{lemma}\label{P0}
If $X$ is a semi-complete subgraph of a DAT-free digraph $H$, then for any pair of vertices invertible in $H$ their in-neighbourhoods 
in $X$ are comparable by inclusion.

The same holds for their out-neighbourhoods.
\end{lemma}

\begin{proof}
We show that if $x, y \in X$ is an invertible pair, then $N^+(x) \cap X \subseteq N^+(y) \cap X$ or $N^+(y) \cap X \subseteq N^+(x) \cap X$. 
The other proof for $N^-$ is symmetric. Suppose first that $xy$ is a single edge and $yt$ is an edge while $xt$ isn't. Then $tx$ is a 
single edge and $xyt$ is isomorphic to either three-cycle $T$, which contains a DAT, or to a valid copy of the digraph $R$, thus it 
also contains a DAT, both according to Lemma \ref{small}. On the other hand, if $xy$ is a double edge, i.e., both $xy$ and $yx$ are 
edges, and if $xs, yt$ are also edges while $xt, ys$ are not, then we may assume that $x, y, s, t$ induce a valid copy of $Q$. Indeed, 
we may assume $xs$ is a double edge, else $xsy$ would again be a valid copy of $R$ with a DAT (because the single edge pair 
$(s,y)$ is in the same strong component as $(x,y)$, via the path $(x,y)(x,t)(s,t)(s,y)(x,y)$ in the pair digraph, and hence $sy$ is 
invertible). By symmetry, we may also assume $yt$ is a double edge. Moreover, we may also assume that $st$ is a double edge 
because a single edge in either direction would yield another valid copy of $R$. The remaining four-vertex digraph is exactly a copy 
of $Q$ and since $(s,y), (t,x)$ are in the same self-coupled strong component as $(x,y)$, it is a valid copy, and has a DAT by Lemma 
\ref{small}.
\end{proof}

\begin{corollary}\label{row}
Every DAT-free semi-complete digraph $X$ has a conservative commutative polymorphism defined on pairs from $X$. 

In particular, $H$ is not semi-complete.
\end{corollary}

\begin{proof}
We construct a conservative commutative polymorphism $f$ on $X$ by modifying the canonical polymorphism $F$ on pairs that 
are invertible in $H$, keeping $f(a,b)=F(a,b)$ for all other pairs $(a,b)$ (where $F$ is already commutative). For an invertible 
pair $(a,b) \in X \times X$, we replace $F(a,b)=b$ by $f(a,b)=a$ if the out-neighbourhood of $a$ contains the out-neighbourhood 
of $b$ and $f(a,b)=b$ if the out-neighbourhood of $b$ contains the out-neighbourhood of $a$. (The out-neighbourhoods are 
comparable by Lemma \ref{P0}; if $N^+(x)=N^+(y)$, we arbitrarily order $V(H)$ and always assign the earlier value in this ordering.) 
The mapping $f$ is clearly conservative and commutative, and to verify that $aa', bb' \in E(H)$ implies $f(a,b)f(a',b') \in E(H)$ we 
may focus on the case when $(a,b)$ is non-invertible, else the vertex with the larger out-neighbourhood has an edge to both $a', b'$.
Thus suppose $f(a,b)=a, f(a',b')=b'$ and $(a,b)$ is non-invertible, i.e., $f(a,b)=F(a,b)=a$. If $(a',b')$ is also non-invertible, then 
$f(a',b')=F(a',b')=b'$; if $(a',b')$ is invertible, then $f(a',b')=b'$ also implies $f(a',b')=F(a',b')$ because $F$ chooses the second coordinate
on invertible pairs. Since on these pairs $f$ agrees with $F$, the edge is preserved. Note that an analogous proof works for 
in-neighbourhoods instead of out-neighbourhoods.

Since $H$ has invertible pairs it cannot have a conservative commutative polymorphism, so it is not semi-complete.
\end{proof}

We therefore assume throughout the rest of the proof that the underlying graph $U(H)$ is not complete.

We now focus on {\em directional boundaries} of vertices in the cutset $X$ in individual components of $U(H)-X$. The directional 
boundaries in a component $A$ are the sets $N^+(x) \cap A$, $N^-(x) \cap A$, with $x \in X$. For both the cutsets considered in 
our proof it will be the case that the directional boundaries are nested, i.e., there are no vertices $a b, x, y$ such that
$[xa \in E(H), xb \not\in E(H)$ or $ax \in E(H), bx \not\in E(H)]$ and $[yb \in E(H), ya \not\in E(H)$ or $by \in E(H), ay \not\in E(H)]$. 
(Note that if the directional boundaries of $X$ in $A$ are nested, then so are the out-neighbourhoods of $A$ in $X$ as well as the
in--neighbourhoods of $A$ in $X$.) 

A {\em weak anchor} of a component $A$ of $U(H)-X$ is a vertex $u$ non-adjacent to $A$ in $U(H)$ and such that $(a,u)$ is 
invertible for all $a \in A$. We denote by $X'$ the subset of $X$ consisting of the neighbours in $U(H)$ of $u$. The existence 
of (versions of) a weak anchor will be in common to both our choices of $X$, and it is the ingredient that ensures that the 
boundaries are nested. It also ensures an additional property: we say that a conservative polymorphism $f$ {\em absorbs} 
a set $T$ if $f(x,y) \in T$ as long as at least one of $x, y$ is in $T$.

\begin{lemma}\label{newway}
Suppose $H$ has a semi-complete subgraph $X$, and let $A$ be a component of $U(H)-X$ which has a weak anchor $u$.
Then the directional boundaries of the vertices of $X'$ in $A$ are nested.

Moreover, there is a conservative commutative polymorphism $f_A$ on the subgraph induced by $A$ that absorbs all directional 
boundaries of $X'$.
\end{lemma}

\begin{proof}
We first construct the local polymorphism $f_A$ on the subgraph induced by $A$. Set, for $a, b \in A$, the value $f(a,b)=f(b,a)=a$ 
if there exists an $x \in X'$ with $xa \in E(H), xb \not\in E(H)$ or $ax \in E(H), bx \not\in E(H)$, i.e., if some directional boundary 
contains $a$ but not $b$. Then we recall the second part of Lemma \ref{canon}. In order to extend this set of values to a polymorphism, 
we shall show that a pair in which the first coordinate is pre-assigned cannot reach a pair in which the second coordinate is pre-assigned
using a walk with vertices in $H^+$ that are pairs of vertices of $A$.
So suppose for contradiction that there is a walk in $H^+$ from $(a,b)$ to $(c,d)$, where some $x \in X'$ has $xa \in E(H)$ but 
$xb \not\in E(H)$, and some $y \in X'$ has $yd \in E(H)$ but $yc \not\in E(H)$. (The cases when one or both of these edges and 
non-edges are reversed are similar.) In this case we also obtain a DAT on $u, a, b$, where $u$ is a weak anchor of $A$. 
One set of walks keeps $u$ fixed while moving $b$ to $a$ on a shortest path in the connected component $A$, holding 
$a$ also fixed. The second set keeps $b$ fixed while moving $a$ through $x$ to $u$, also holding $u$ fixed. (There is an edge
between $x$ and $u$ because $x \in X'$.) Finally, the third set starts with the assumed walks that take $a$ to $c$ and $b$ to $d$ 
and adds a third walk holding $u$ fixed; then moves $d$ through $y$ to $u$ while holding both $c$ and $u$ fixed. This is a DAT 
because there are no edges between $A$ and $u$, no avoiding edges in walks in $H^+$, plus the missing edge between 
$c$ and $y$ in the same direction as the edge between $d$ and $y$; moreover, all the final pairs $(u,a), (b,u), (c,u)$ are invertible 
because $u$ is a weak anchor of $A$.

Since $A$ induces a proper subgraph of $H$, minimality implies that it has no invertible pairs. Thus the second statement of 
Lemma \ref{canon} defines a polymorphism $f_A$ extending our predefined values $f$ to all of $A$. This polymorphism is 
clearly conservative, and it is commutative, since there are no invertible pairs. 

To prove that $f_A$ absorbs all directional boundaries of $X'$, observe that if some $x \in X'$ has $xa \in E(H)$ but $xb \not\in E(H)$, 
or $ax \in E(H)$ but $bx \not\in E(H)$, then $f_A(a,b)=f_A(b,a)=a$. This follows from the way the predefined values $f$ were chosen.

Finally, to prove the first claim, note that the same DAT works when $(c,d)=(a,b)$, i.e., there do not exist vertices $a, b \in A, x, y \in X'$ 
such that [$xa \in E(H)$ but $xb \not\in E(H)$ or $ax \in E(H)$ but $bx \not\in E(H)$] and [$yb \in E(H)$ but $ya \not\in E(H)$ or 
$by \in E(H)$ but $ay \not\in E(H)$]. Thus the directional boundaries are nested as claimed.
\end{proof}

We have noted above that the minimality of $H$ implies that there are no pairs invertible within a component $A$; we note for future 
reference that there may however exist in $A$ invertible pairs of $H$, with inverting walks that include vertices outside of $A$.

\section{The first clique cutset $S$}

Since $U(H)$ is chordal and not a clique, it has two nonadjacent simplicial vertices \cite{dirac}. For a vertex $w$ we let $N[w]$
denote the closed neighbourhood of $w$ in $U(H)$. We now assume that $w$ is a vertex that among all vertices of $H$ 
maximizes the size of the largest component $J$ of $U(H) - N[w]$. Let $S$ denote the neighbours of $J$ which are also 
neighbours of $w$, and let $M$ denote the set of vertices of $H$ obtained by removing $S$ and $J$. Note that $M$ has 
no edges to $J$ in $U(H)$. On the other hand, every vertex $m$ of $M$ is adjacent to each vertex $s$ in $S$, else removing 
$m$ and all its neighbours would leave the connected set $J \cup s$ in $U(H)$ contradicting the maximality of $w$. Since 
each vertex of $S$ is adjacent to $w$ and has a neighbour in $J$, any two vertices of $S$ are adjacent, else there is a 
chordless cycle longer than three contradicting chordality of $U(H)$; hence $S$ is a clique in $U(H)$. 

Consider the components of $U(H) - S$: in addition to $J$ they are the components induced by $M$. As noted above, these
additional components are completely adjacent to $S$. We now prove that $J$ has a vertex adjacent to all $s \in S$. This is 
certainly true if $J \cup S$ is a clique, and otherwise the subgraph of $U(H)$ induced by $J \cup S$ must have two nonadjacent
simplicial vertices, so one of them must be in $J$ since $S$ is a clique. We can remove such a simplicial vertex without
disconnecting the set $J$ and still have the property that $S$ is the set of neighbours of the reduced $J$. (These facts follow
from the fact that the removed vertex was simplicial, i.e., its neighbourhood was a clique in $U(H)$.) Thus we can continue
this way until $J$ is reduced to a single vertex. A {\em portal} of a component $C$ of $U(H) - S$ is a vertex in $C$ adjacent 
to all vertices in $S$. We have just shown that $J$ has a portal. For $C \neq J$ we recall that every vertex $m \in M$ is 
adjacent to each vertex $s$ in $S$, whence every vertex of $C$ is a portal. 

Consider an invertible pair $(a,b)$ where $a \in A$ and $b \in B$ are in two different components of $U(H) - S$. Since there are 
no edges between $A$ and $B$, all pairs in $A \times B$ are in the same self-coupled strong component of $H^+$. We say that 
such components $A, B$ are {\em linked}. Those pairs $A, B$ of components of $U(H) - S$ that are not linked still have all pairs 
$(a,b), a \in A, b \in B$ in the same strong component of $H^+$, and hence $F$ assigns to each pair in $A \times B$ the first 
coordinate, or $F$ assigns to each pair in $A \times B$ the second coordinate. We say that $A$ {\em wins} over $B$ if $F(a,b)=a$ 
for all $(a,b) \in A \times B$ and $B$ wins over $A$ if $F(a,b)=b$ for all $(a,b) \in A \times B$.

\begin{lemma}\label{link}
Each component $A$ of $U(H) - S$ is linked to some other component.
\end{lemma}

\begin{proof}
Otherwise some component $A$ wins or loses to all other components.

If $A$ loses to some component $B$, i.e., $F(a,b)=F(b,a)=b$ for all $a \in A, b \in B$, then $F(s,a)=F(a,s)=s$ for all $s \in S, a \in A$.

Indeed, if $p$ is a portal of $B$, then $F(p,a)=F(a,p)=p$ whence $F(s,a)=F(a,s)=s$ since $F$ is a polymorphism and $p$ and $a$ are 
not adjacent in $U(H)$. Thus no invertible pair $(u,v)$ has $u \in A$ and $v \not\in A$. This means in particular that each self-coupled 
component $C$ consists of pairs entirely in $A$ or entirely outside of $A$. If an invertible pair $(u,v)$ with $u \in A, v \in A$ has an edge 
$(u,v)(x,y) \in E(H^+)$ to an invertible pair $(x,y), x \not\in A, y \not\in A$, then $(u,v)(u,y), (u,y)(x,y)$ are also edges in $H^+$, whence 
$(u,y)$ is invertible with $u \in A, y \not\in A$. This contradicts the minimality of $H$, as either $A$ or $H - A$ contains a self-coupled 
component and hence is a smaller counterexample.

Otherwise $A$ wins over every other component $B$, and the same logic shows that $F(s,b)=F(b,s)=s$ where $s \in S, b \in B$ for 
all $B$. Thus no invertible pair $(u,v)$ can have $u \in A \cup S$ and $v \not\in A \cup S$, resulting in a similar contradiction.
\end{proof}

We conclude that for each component $A$ of $U(H) - S$ there is another component $B$ such that all pairs in $A \times B$ are invertible.
Recall that $B$ has a portal, say $b$, which is adjacent to all vertices of $S$. Of course $b$ is not adjacent to any vertex of $A$. Thus
$b$ is a weak anchor with the additional property that $b \in H - S - A$ and $b$ is adjacent to all vertices of $X=S$ (i.e., $X'=X=S$). Such
a special case of a weak anchor will be called an anchor.

In other words, an {\em anchor of the component $A$} is a portal of a different component $B$ of $U(H)-S$, such that each pair $(a,b)$ 
is invertible, for $a \in A, b \in B$. Sometimes we also say $b$ is an anchor of $a$ if $a \in A, b \in B \neq A$, $b$ is a portal of $B$, and
$(a,b)$ is invertible. 

So we have shown the following corollary.

\begin{corollary}
Each component of $U(H)-S$ has an anchor.
\end{corollary}

The most relevant properties of the first partition are summarized in the following theorem.

\begin{theorem}\label{part}
If $H$ is a minimum counterexample, then $U(H)$ is a chordal graph which is not a clique and has 
a clique cutset $S$ such that every component $C$ of $U(H)-S$ has an anchor. 

Moreover, each component $C$ has a portal, and if $C \neq J$, then each vertex of $C$ is a portal.
\end{theorem}

For a component $A \neq J$ we can also take advantage of the fact that every vertex $s \in S$ is completely adjacent to $A$
in $U(H)$. By Lemma \ref{newway} $N^+(s) \cap A$ and $N^-(s) \cap A$ are comparable and together they cover $A$, so
at least one of these sets must equal $A$. In particular, this means 
that $sa \in E(H)$ for all $a \in A$, or $as \in E(H)$ for all $a \in A$. Thus each vertex of $S$ has all of $A \neq J$ in its in-set or 
its out-set (or both).

We now show that the canonical polymorphism $F$ absorbs $S$ for all non-invertible pairs.

\begin{lemma}\label{below}
The canonical polymorphism $F$ has $F(x,y)=F(y,x)=x$ for any non-invertible pair $x, y$ with $x \in S, y \not\in S$.
\end{lemma}

\begin{proof}
The canonical polymorphism is commutative on non-invertible pairs, so $F(x,y)=F(y,x)$. Assuming $y$ is in a component $A$ 
with anchor $b$, we have $(y,x)(y,b) \in E(H^+)$. Thus $F(y,x)=y$ would contradict the fact that $F$ chooses the second coordinate
for invertible pairs, and hence $F(y,b)=b$.
\end{proof}

In the rest of the proof we show how to combine these polymorphisms $f_A$ on disjoint components $A$ into one polymorphism 
on the entire digraph $H$, including the set $S$.

We first define another relation between components of $U(H)-S$. We say that {\em $A$ dominates $B$} if for every vertex 
$s \in S$ we have $sy \in E(H)$ for all $y \in A$ as long as $sx \in E(H)$ for some $x \in B$, and symmetrically, $ys \in E(H)$ 
for all $y \in A$ as long as $xs \in E(H)$ for some $x \in B$ (possibly different from the first $x$). Equivalently, $A$ does not
dominate $B$ if for some $s \in S, x \in A, y \in B$ we have $sy \in E(H), sx \not\in E(H)$ or $ys \in E(H), xs \not\in E(H)$. 
We note that domination is transitive, i.e., if $A$ dominates $B$ and $B$ dominates $C$, then $A$ dominates $C$. 
It is not antisymmetric, i.e., it is possible that $A$ dominates $B$ and $B$ dominates $A$ with different components $A, B$; 
but in such a case, all vertices $a \in A$ and $b \in B$ have edges to or from exactly the same vertices $s \in S$. 
It is also possible that $A$ and $B$ are not comparable by domination, i.e., that $A$ does not
dominate $B$ and $B$ does not dominate $A$. However, the transitivity of domination implies that amongst any family of
components that are mutually comparable by domination there is a (possibly not unique) {\em maximum} component that
dominates all the others.

We next proceed to explore how domination is related to winning and to being linked.

\begin{lemma}\label{domino}
If $A$ wins over $B$, then $A$ dominates $B$.

Furthermore, if $A, B$ are linked and $A$ loses to at least one other component, then $A$ also dominates $B$.
\end{lemma}

\begin{proof}
Suppose $A$ wins over $B$ but some (say) $sy \not\in E(H)$ for $s \in S, y \in B$, while $sx \in E(H)$ with $x \in A$. 
(The proof in the alternative case $xs \not\in E(H), ys \in E(H)$ is similar.) Thus $(s,y)(x,y) \in E(H^+)$. In fact, we also 
have $(x,y)(s,y) \in E(H^+)$, i.e., $(x,y)$ and $(s,y)$ are in the same strong component of $H^+$. Since $A$ wins over
$B$ we must have $F(x,y)=y$ and consequently $F(s,y)$ cannot be $s$. This is a contradiction, since $(s,y)$ is 
non-invertible (being in the same strong component as $(x,y)$), so $F(s,y)=s$ by Lemma \ref{below}, and $(s,y)(x,y) \in E(H^+)$
contradicts $F(x,y)=y$.

The second statement has a similar proof, using the following observation from the beginning of the proof of Lemma \ref{link}.
If $A$ loses to some component $C$, i.e., $F(a,c)=F(c,a)=c$ for all $a \in A, c \in C$, then $F(s,a)=F(a,s)=s$ for all $s \in S, a \in A$.
Therefore we have $F(y,s)=F(s,y)=s$ for $y \in A, s \in S$. If $A$ did not dominate $B$ then, say, some $sa \not\in E(H), sb \in E(H)$.
This would mean that $(a,b)(a,s), (a,s)(a,b) \in E(H^+)$ and hence $(a,s)$ is in the same strong component of $H^+$ as $(a,b)$, 
which is invertible because $A, B$ are linked. This contradicts the above fact that $F(s,a)=F(a,s)=s$ for all $s \in S, a \in A$.
\end{proof}

We now divide the proof into the next two sections, according to whether or not all pairs of components of $U(H)-S$ are comparable 
by domination.

\section{The case when all components are comparable.}

We shall explain how to combine the family of conservative commutative polymorphisms $f_A$, over all components $A$ of $U(H)-S$
into a global conservative commutative polymorphism $f$ on $H$.

{\bf As a first step, we define a polymorphism $g$ on $H - S$.} For pairs within any one component $A$ of $U(H)-S$ we use the commutative
conservative polymorphism $f_A$, i.e., we let $g(x,y)=f_A(x,y)$ for $x, y \in A$. For cross pairs $x \in A, y \in B$ in two different components
we set $g(x,y)=g(y,x)=x$ if $A$ dominates $B$. (If each of $A, B$ dominates the other, we choose the value in the earlier component in some 
fixed ordering of the components.) It is easy to see that this mapping $g$ is a polymorphism, using the definition of domination and the fact 
that there are no edges between components of $U(H)-S$. The polymorphism $g$ is obviously conservative and commutative; it also has 
an additional property that will turn out to be useful. 

\begin{lemma}\label{absolon}
The polymorphism $g$ on $H-S$ absorbs all directional boundary sets of $S$.
\end{lemma}

\begin{proof}
The lemma claims that $g(a,b) \in N^+(s)$ if at least one of $a, b$ belongs to $N^+(s)$ (and similarly for $N^-(s)$).
To prove the lemma, we show that if some $s \in S$ has $sa \in E(H)$ but $sb \not\in E(H)$ or $as \in E(H)$ but $bs \not\in E(H)$, 
then $g(a,b)=a$. If $a, b$ are in the same component $A$, this follows from Lemma \ref{newway} with $X=S$. If $a \in A, b \in B$ 
then the assumption means that $B$ does not dominate $A$ and the conclusion follows, because then $A$ dominates $B$, as we 
assumed all pairs are comparable by domination.
\end{proof}

\begin{proposition}\label{run}
There exists a conservative commutative polymorphism $f$ of $H$ extending the polymorphism $g$.
\end{proposition}

\begin{proof}
We extend $g$ to all pairs of vertices in $H$ as follows.
We let $f(x,y)=g(x,y)$ for pairs $x, y \not\in S$. For pairs $x \in S, y \not \in S$, we define $f(x,y)=f(y,x)=x$. Finally, for pairs 
$x, y \in S$ we define $f(x,y)$ to be $F(x,y)$ if $x, y$ is non-invertible, and for invertible pairs $x, y \in S$ we define $f(x,y)$ 
to be the vertex with the larger out-neighbourhood in $S$ (and again if the out-neighbourhoods are the same, we choose the earlier 
vertex in some fixed ordering). Recall that $S$ induces a semi-complete digraph, and hence by Lemma \ref{P0}, any two vertices that 
are invertible have out-neighbourhoods that are comparable. We note for future reference that this definition may not work, but in that
case we will be able to use in-neighbourhoods instead of out-neighbourhoods for the values $f(x,y)$ with $x, y \in S$ invertible.

It remains to verify that $f$ is a polymorphism; it is obviously conservative and commutative, by the definition. 
To prove that it is indeed a polymorphism, consider $(x,y)$ and $(x',y')$ such that $xx', yy' \in E(H)$, and proceed
to prove that $f(x,y)f(x',y') \in E(H)$. The definition of $f$ ensures that this is the case if none of $x, x', y, y'$ is in $S$,
and Corollary \ref{row} does the same when all of $x, x', y, y'$ are in $S$. 

We now consider the remaining options in turn.

{\bf Suppose $x, y \in S$ and $x', y' \not\in S$}, and without loss of generality assume $f(x,y)=x$. Then $x'$ is in a directional out-boundary
of $x$ and hence $f(x',y')$ is also in that boundary, whence $f(x,y)f(x',y') \in E(H)$ as required. If $x', y' \in S$ and $x, y \not\in S$, the 
argument is the same, using directional in-boundary instead of out-boundary. Similarly, if $x \in S, y \not\in S$ and $x', y' \not\in S$ or
$y \in S, x \not\in S$ and $x', y' \not\in S$ (using the directional out-boundary of $y$), or the two cases when $x, y \not\in S$ and one
of $x', y'$ is in $S$ (using the directional in-boundaries).

{\bf Consider next the case when $x, y, x' \in S$ and $y' \not\in S$.} Then $f(x',y')=x'$, so if $f(x,y)=x$ we have $xx' \in E(H)$ by assumption.
Thus assume that $f(x,y)=y$; if $x, y$ is invertible, then $yx' \in E(H)$ because of out-neighbourhood containment. If $x, y$ is non-invertible, 
it turns out that we have $yx' \in E(H)$ as well. To see this, recall the canonical polymorphism $F$ was used for non-invertible pairs in $S$. 
Since we are assuming $f(x,y)=y$, that means that $F(x,y)=y$ and so $F(y,x)=y$ as well, because $F$ is commutative on non-invertible 
pairs. Staying with the canonical polymorphism $F$, we observe that $F(y',x')$ must be $x'$; if $y', x'$ is invertible $F$ selects the 
second component and if $y', x'$ is non-invertible then $F(y',x')=x'$ by Lemma \ref{below}. Since $F$ is a polymorphism this means 
that $F(y,x)F(y',x')=yx' \in E(H)$.

{\bf If $x, y' \in S$ and $x', y \not\in S$}, we have $f(x,y)=x, f(x',y')=y'$ so $f(x,y)f(x',y')=xy' \in E(H)$ unless $xy' \not\in E(H)$. Since $S$ is
semi-complete, this would mean that $y'x \in E(H)$ is a single edge in $H$ with an edge $yy'$ entering $y'$ and an edge $xx'$ leaving
$x$. This is not possible:

\begin{lemma}\label{gap}
If $st \in E(H)$ but $ts \not\in E(H)$ with $s, t \in S$ then there is no edge from $H-S$ to $s$ or there is no edge from $t$ to $H-S$.
\end{lemma}

\begin{proof}
If we should have $us, tv \in E(H)$ for $u, v \not\in S$, then $(t,u)(v,s) \in E(H^+)$. Note that $F(v,s)=s$ whether $(v,s)$ is invertible 
(by the definition of $F$), or non-invertible (by Lemma \ref{below}). Thus $F(t,u)=u$ which by the same token means that $(t,u)$ is
invertible. By skew symmetry $(s,v)(u,t) \in E(H^+)$ and an analogous argument shows that $(s,v)$ is also invertible. The walk
$(t,u)(t,s)(v,s)$ in $H^+$ shows that all three pairs involved ($(t,u), (t,s), (v,s)$) are invertible and in the same self-coupled strong 
component of $H^+$. Since $u, v \not\in S$ there is a vertex $r = g(u,v) \not\in S$ such that $rs \in E(H)$ (because $g$ absorbs 
all boundaries and $u$ is in the in-boundary of $s \in S$) and $tr \in E(H)$ (because $v$ is in the out-boundary of $t$). This yields 
a triangle $rst$ in which $st$ is a single edge and invertible pair. If $tr$ or $rs$ is also a single edge, then we have a valid $T$ (if 
both were single), or valid $R$ (if one was single and one double). Thus both must be double edges, i.e., we have the edges 
$tr, rs, st, rt, sr$. Let $w$ be an anchor of the component of $r$; thus $wr \not\in E(H)$, the pair $w, r$ is invertible, and 
$wt, ws \in E(U(H))$. Then $w, r, t, s$ induce a valid copy of $O$ or $I$ or $D$ from Lemma \ref{small}.
\end{proof}

{\bf Complications arise in the final case $x, x', y' \in S$ and $y \not\in S$.} In particular, a problem may occur when $f(x,y)=x, f(x',y')=y'$ 
and $xy' \not\in E(H)$ . We now analyze how this situation can occur. If $x, y$ is non-invertible, then $F(x,y)=x$ by Lemma \ref{below}. 
Note that $F(x',y')=y'$ also, because $F$ chooses the second coordinate on invertible pairs and agrees with $f$ on non-invertible 
pairs from $S$. Given that $F$ is a polymorphism, we must have $xy' \in E(H)$. On the other hand, if $x', y'$ is non-invertible,
then $F(y,x)=x$ (by Lemma \ref{below} for non-invertible $(y,x)$, else by the definition of $F$ on invertible pairs) and $F(y',x')=y'$ 
(because $F$ is commutative on non-invertible pairs and $F(x',y')=f(x',y')=y'$), resulting in the same contradiction. 
In the remaining case where both $x, y$ and $x', y'$ are invertible 
pairs, we have the following situation. There are edges $(x,y)(x,y'), (x,y')(x',y')$ in $H^+$, and all three pairs $(x,y), (x,y'), (x',y')$
are in the same self-coupled component. Note also that there is a single edge $y'x \in E(H)$, as $S$ is a clique in $U(H)$ and
$xy' \not\in E(H)$ by assumption.

If this very specific situation occurs (there are vertices $x, x', y' \in S, y \not\in S$, the pairs $(x,y)$, $(x,y')$, $(x',y')$ are invertible,
$y'x$ is a single edge, and $xx', yy' \in E(H)$), we redefine $f$ as suggested above, by using in-neighbourhoods. Specifically, we define
$f$ as before, except we modify the definition in the case when $x, y \in S$ is an invertible pair. In that case we let $f(x,y)$ be the 
vertex with the larger in-neighbourhood (and again if the in-neighbourhoods are the same, we choose the earlier vertex in some 
fixed ordering). Going through the above proof again with this definition, we arrive at the complementary problematic situation where
there are vertices $a, a', b' \in S, b \not\in S$, $ab'$ is a single edge, $(a,b'), (a',b'), (a,b)$ are invertible pairs, and $a'a, b'b \in E(H)$.
It turns out that both these problems cannot occur.

\begin{lemma}\label{conflict}
If there are vertices $x, x', y' \in S, y \not\in S$ such that $xx', yy', y'x \in E(H), xy' \not\in E(H)$, and the pairs $(x,y), (x,y')$ are 
invertible, then there do not exist vertices $a, a', b' \in S, b \not\in S$ such that $a'a, b'b \in E(H), b'a \not\in E(H)$, and the pairs 
$(a,b), (a,b')$ are invertible.
\end{lemma}

\begin{proof}
Suppose that $x, x', y' \in S, y \not\in S$, $xx', yy', y'x \in E(H), xy' \not\in E(H)$, and the pairs $(x,y), (x,y')$ are invertible.
Lemma \ref{gap} implies that there is no edge $xz, z \not\in S$. We now observe that there is a vertex $q$ that lies in all 
non-empty directional boundaries of $S$. We had proved before that directional boundaries are nested within each component
of $U(H)-S$, but now we have a stronger nesting within all $U(H)-S$. To see that, suppose that $a$ lies in a directional boundary
$U$ but not directional boundary $W$, while $b$ lies in $W$ but not $U$. Then Lemma \ref{absolon} means that $g(a,b)$
lies both in $U$ and in $W$, which would not make it conservative. Then $qy' \in E(H)$ because the in-boundary of $y'$ contains 
$y$ and hence it also contains $q$. Consider an anchor $z$ of the component containing $q$; it is adjacent in $U(H)$ to all vertices
of $S$, in particular $zx \in E(H)$ (because $xz$ is not possible), whence $qx \in E(H)$. Moreover, $zy' \not\in E(H)$, else $z, q, x, y'$ 
form a valid copy of $O$. Since the anchor $z$ must have all edges to $S$ in $U(H)$, we must have $y'z \in E(H)$, a single edge. 
Also, the pair $(z,y')$ is invertible, because it lies in the same self-coupled strong component of $H^+$ as $(z,q)$ via the walk 
$(z,q)(z,y')(z,q)$. Thus the three vertices $z, y', q$ have a single edge $y'z$ and no edge between $z$ and $q$, where $(y',z)$
and $(q,z)$ are invertible.

Now suppose for a contradiction that we also have vertices $a, a', b' \in S, b \not\in S$ such that $a'a, b'b \in E(H), b'a \not\in E(H)$, 
and the pairs $(a,b), (a,b')$ invertible. Repeating the corresponding arguments of the above proof, we can use the same vertex $q$
and the same anchor $z$ of the component containing $q$, and arrive at the situation in which $zb' \in E(H)$ is a single edge and an
invertible pair. Note that $y'z, zb'$ are single edges (thus $y' \neq b'$) and invertible pairs, and $S$ is semi-complete. In order to avoid a 
valid $T$ or $R$, we must have $y'b' \in E(H)$, as a single edge. This contradicts Lemma \ref{gap} because of the edges $yy', b'b \in E(H)$.
\end{proof}

So this resolves the problem when all components are comparable by domination -- it verifies the claim that one of the possible 
definitions of $f$ is a polymorphism of $H$, i.e., satisfies
$xx', yy' \in E(H)$ implies $f(x,y)f(x',y') \in E(H)$. (The possible definitions of $f(x,y)$ differ only for invertible pairs $x, y \in S$, where
we define $f(x,y)$ to be the vertex with the larger out-neighbourhood or the larger in-neighbourhood in $S$.) In conclusion, we have 
constructed in this case a conservative commutative polymorphism of $H$, in contradiction to the fact that $H$ has an invertible pair. This proves 
Proposition \ref{run} and Theorem \ref{main} in case all pairs of components of $U(H)-S$ are comparable by domination.
\end{proof}

\section{The case when some pairs of components are not comparable.}

We denote by $\mathcal M$ the set of all components of $U(H)-S$ which lose to no other component, i.e., $\mathcal M$ consists 
of all components $A$ such that for every other $B$ the components $A$, $B$ are linked, or $A$ wins over $B$. Note that this 
implies that if $A, B$ are both in $\mathcal M$ then they are linked. Also note that if $A \not\in \mathcal M$ then it is comparable 
by domination to all other components. (This follows from Lemma \ref{domino}.)

\begin{lemma}\label{here}
Amongst any three components $A_1, A_2, A_3$ in $\mathcal M$, some $A_i$, $i=1, 2, 3$, dominates both the others.
\end{lemma}

\begin{proof}
Consider portals of $A_1, A_2, A_3$ and choose, in each component $A_i$, $i=1, 2, 3$, a portal $p_i$ such that $p_i$ belongs to 
all non-empty directional boundary sets $N^+(s) \cap A_i$ and $N^-(s) \cap A_i$, $s \in S$. (Such vertices exist because the directional
boundary sets are nested.) If none of $A_1, A_2, A_3$ dominates both others, then $p_1, p_2, p_3$ yields a DAT. Indeed, say
$A_1$ does not dominate $A_2$ because some $s \in S, y \in A_1, x \in A_2$ have $sy \not\in E(H), sx \in E(H)$. By the extra
property we assumed of the portals, we may take $x=p_2$. So then we get three of the required walks as follows. The first walk
starts at $p_1$ and moves through the component $A_1$ to $y$, while $p_2$ and $p_3$ are held fixed using the loops. Recall
that $sp_2 \in E(H)$. {\bf If we also have $sp_3 \in E(H)$}, then we hold the first walk at $y$ for one more step, while the second
and third walks move from $p_2$ and $p_3$ to $s$ on the backward edges $sp_2, sp_3$. It is easy to check that the first 
walk avoids the second and third walks because of the missing edge $sy$ and the fact that there are no edges between the 
components. Moreover, $y, s$ is an invertible pair because $(y,s)(y,p_2), (y,p_2)(y,s) \in E(H^+)$, i.e., $(y,s)$ and $(y,p_2)$ are
in the same strong component. This must be a self-coupled component because $A_1, A_2$ are linked, as they are both in 
$\mathcal M$. {\bf On the other hand, if $sp_3 \not\in E(H)$}, then we must have $p_3s \in E(H)$ because $p_3$ is a portal, i.e.,
adjacent in $U(H)$ to all vertices of $S$. In this case we take two steps from $y, p_2, p_3$ on all three walks --$yp_2p_2, ysp_3, yp_3p_3$.
Checking the missing edges and invertibility follows the same logic as before, and the tip $(y,p_3)$ is invertible because $A_1, A_3$
are linked. This supplies walks from the portal $p_i$ such that $A_i$ does not dominate both other components. If this is true for 
each $A_i$, we obtain a DAT.
\end{proof}

{\bf Now suppose that components $A, B$ of $U(H)-S$ are not comparable by domination}, and choose $A \neq J$; recall that each 
vertex of such a component $A$ is completely adjacent to $S$. Since $A, B$ must be linked, neither of them can lose against a third 
$C$ by Lemma \ref{domino}. Thus $A, B \in \mathcal M$. Any component $C$ in $\mathcal M$ different from $A, B$ dominates both 
$A$ and $B$ by Lemma \ref{here}. Moreover, since in $U(H)$ each vertex of $A$ is adjacent to each vertex of $S$, and the directional
boundaries of $S$ in $A$ are nested, for every $s \in S$ we must have $N^+(s) \cap A$ nested with $N^-(s) \cap A$ as well as
$(N^+(s) \cap A) \cup (N^-(s) \cap A) = A$. It follows that at least one of $N^+(s) \cap A$ and $N^-(s) \cap A$ is equal to $A$, i.e.,
we have proved the following helpful fact.

\begin{lemma}\label{dva}
For every $s \in S$ we have $sa \in E(H)$ for all $a \in A$, or $as \in E(H)$ for all $a \in A$ (or both).
\end{lemma}

\begin{lemma}\label{others}
All components of $U(H)-S-A$ are comparable by domination.
\end{lemma}

\begin{proof}
Any component $C \not\in \mathcal M$ is comparable with all other components, because it loses to some component and 
so for any other component $D$ it either wins over $D$ and hence dominates it, or $C$ loses to $D$ and hence is dominated
by $D$, or $C, D$ are linked and hence $C$ dominates $D$ by Lemma \ref{domino}. It remains to consider two components 
$C, D \in \mathcal M$ different from $A$. Amongst $A, C, D \in \mathcal M$, one must dominate both the others; we claim it 
cannot be $A$. Indeed, if $A$ dominated $C$ then using the fact that $C$ dominates $B$ we would have $A$ dominate $B$, 
or $C=B$ in which case we also have $A$ dominate $B$, which is not the case. Thus one of $C, D$ dominates the other. 
\end{proof}

{\bf Let $Z$ be a maximum component of $U(H)-S-A$}, i.e., $Z$ dominates all of the other component of $U(H)-S-A$. (The choice
of $Z$ may be not unique.) We claim that {\bf $A$ and $Z$ are linked}; otherwise $A$ would win over $Z$, hence dominate it by
Lemma \ref{domino}, and since $Z$ dominates $B$ (or $Z=B$) we would also get $A$ dominate $B$, which is not the case. 

{\bf We also denote by $q$ the vertex in $Z$ which lies in all non-empty directional boundaries in $Z$.} If $zs \in E(H)$ for 
$z \in Z$ then $qs \in E(H)$
for $s \in S$, and similarly $sz \in E(H)$ implies $sq \in E(H)$ for $s \in S, z \in Z$. Since $Z$ dominates all other components of
$U(H)-S-A$, this means that $xs \in E(H)$ for any $x \in U(H)-S-A$ implies $qs \in E(H)$ and $sx \in E(H)$ for any $x \in U(H)-S-A$ 
implies $sq \in E(H)$ for $s \in S$. 

Now for vertices of $A$, we distinguish between those vertices $x \in A$  that have all adjacencies to and from $S$ that $q$ has, 
and those $x \in A$ that miss some of those adjacencies. (Because of the choice of $q$, this means all adjacencies to and from 
$S$ that any vertex of any component other than $A$ has.) Specifically, let $\mathcal A$ be a collection of directional boundaries
obtained as follows: if $sq \in E(H)$ then put $N^+(s) \cap A$ into $\mathcal A$, and if $qs \in E(H)$ then put $N^-(s) \cap A$ into 
$\mathcal A$. Since the directional boundaries of $S$ are nested by Lemma \ref{newway} with $X=S$, the intersection of all 
elements of boundaries in the non-empty chain $\mathcal A$ is a directional boundary of some vertex $s_0$. Suppose that it 
is the out-boundary of $s_0$, i.e., $s_0q \in E(H)$ and $N^+(s_0) \cap A$ is the intersection of all boundaries in $\mathcal A$. 
(In the symmetric case where $qs_0 \in E(H)$ and the intersection is $N^-(s_0) \cap A$, reverse all edge-directions in what
follows.) {\bf Now we let $R=N^+(s_0) \cap A$ and $L=A - R$.} Note that if $L$ were to be empty, $A$ 
would dominate all other components, including $B$ which we assumed was not the case. Therefore $R \neq A$ and hence 
using Lemma \ref{dva} we conclude that $N^-(s_0) \cap A=A$; in other words, $as_0 \in E(H)$ for all $a \in A$, and vertices 
$a \in R$ also have $s_0a \in E(H)$ (so are doubled edges), while the vertices $a \in L$ only have the single edges $as_0$.

\begin{lemma}\label{cliq}
The set $L$ induces a complete subgraph of $U(H)$.
\end{lemma}

\begin{proof}
If $x, y \in L$ are non-adjacent in $U(H)$, there is a DAT formed on $x, y, q$ with tips $(x,y), (y,x), (q,y)$. Indeed, as noted above,
we have $xs_0, ys_0 \in E(H)$ and $s_0x, s_0y \not\in E(H)$ but $s_0q \in E(H)$ (or conversely in the symmetric case $N^-(s_0)=A$).
Thus for keeping $x$ distinguished we can use a walk of length two from $q$ through $s_0$ to $y$ while holding $x, y$ fixed, and for 
keeping $y$ distinguished we can use a walk of length two from $q$ through $s_0$ to $x$ while holding $x, y$ fixed, reaching tips 
$(x,y), (y,x)$. Finally, we can use the walk from $x$ to $y$ in $U(A)$ while distinguishing $q$ by staying fixed at $q$ and also holding 
$y$ fixed. The final tip $(q,y)$ is invertible because $A$ and $Z$ are linked, and the other tips $(x,y), (y,x)$ lie in the same strong 
component of $H^+$ because of the path $(x,q)(x,s_0)(x,y)(s_0,y)(q,y)$ that begins and ends in the self-coupled strong component 
linking $A$ and $Z$, hence all three are invertible.
\end{proof}

\begin{lemma}\label{convex}
Any induced path in $U(A)$ joining two vertices of $R$ lies entirely in $R$.
\end{lemma}

\begin{proof}
If an induced path between $x \in R$ and $y \in R$ contained a vertex $z \in L$, then there is a DAT with base $x, y, q$. Specifically,
for $s_0$ we have $s_0z \not\in E(H)$, but $s_0q \in E(H)$ and hence $s_0x, s_0y \in E(H)$. This allows us to construct the claimed
DAT as follows. The walk separating $x$ starts as the induced path from $x$ to $y$ all the way to $z$, then takes the loop at $z$ in
the backward direction. The walks from $y$ and $q$ are first held at $y$ and $q$ respectively, and then at the last step meet at $s_0$ 
with the backward edges $s_0q, s_0y$. Since the path between $x$ and $y$ is induced, $y$ is not adjacent in $U(A)$ to any vertex  
before $z$, and at the final step we have $s_0z \not\in E(H)$. Similarly, the walk separating $y$ follows the induced path from $y$ to 
$x$ up to $z$ and then stays at $z$ for one step, while $x$ and $q$ hold at $x$ and $q$ respectively until the last step, where they
take backward edges to $s_0$. Finally, the walk separating $q$ just stays at $q$ while $x$ moves to $y$ along the same induced path
in $U(A)$. Since $q$ is in $Z \neq A$ the first walk avoids the other two walks. Also, the tip $(q,y)$ is invertible since $Z, A$ are linked 
and the tip $(z,s_0)$ (appearing twice) is invertible because it lies in the same strong component of $H^+$ as $(z,q)$, which is invertible
because $Z, A$ are linked. (The walk $(z,q)(z,s_0)(z,q)$ witnesses this fact.)
\end{proof}

The following useful fact is a consequence of the definition of $R$ and the last observation in the paragraph defining $Z$ above.

\begin{lemma}\label{tri}
If $xs \in E(H)$ for $x \in U(H)-S-A$, then $rs \in E(H)$ for all $r \in R$, and similarly for $sx \in E(H)$.
\end{lemma}

\section{The second clique cutset}

We were able to use the partition induced by the first clique cutset $S$ to construct a conservative commutative polymorphism, 
unless there was a pair of components of $U(H)-S$ that were not comparable by domination. That partition ensured that each component 
of $U(H)-S$ had an anchor, which allowed us to conclude that the directional boundaries are nested and absorbing, and the proof followed.
In the remaining case, we do have a pair of incomparable components $A, B$ such that in $A$ every vertex is a portal. We now identify
another partition of the vertices of $U(H)$, starting with the clique $L \subseteq A$. Let $T$ denote the set of vertices of $R$ adjacent to
$L$. We remark that $T$ is also a clique in $U(H)$, otherwise a shortest path joining two non-adjacent vertices of $T$ with all internal vertices 
in $L$ would be an induced path in $U(A)$ contradicting Lemma \ref{convex}. According to \cite{dirac}, $L \cup T$ has a simplicial vertex 
$a_0$; we may assume $a_0 \in L$ -- either because every vertex is simplicial if $L \cup T$ is a clique in $U(H)$, or else because only one 
of two non-adjacent simplicial vertices can be in the clique $T$ if $L \cup T$ is not a clique in $U(H)$, \cite{dirac}. Let $D$ denote the closed
neighbourhood of $a_0$ in $U(A)$, and note that its definition ensures that $D$ is a clique containing $L$. Also observe that $X = S \cup D$
is also a clique because $D \subseteq A$ and every vertex of $A$ is a portal, i.e., $A$ is fully adjacent to $S$. {\bf Note that $a_0$ has no 
edges to $U(H)-X$.} 

We now partition $V(H)$ using the clique cutset $X$; the components of $U(H)-X$ are the {\em old} components of $U(H)-S-A$ plus 
some {\em residual} components, i.e., components of $U(A)-D$. As noted above, $a_0$ is non-adjacent in $U(H)$ to all residual
components.

{\bf If $x$ lies in a residual component, then $(x,a_0)$ is invertible.} 
To see this recall that old components $A$ and $Z$ are linked; thus $(a_0,q)$ is an invertible pair. By the choice of $a_0 \in L, x \in R$, 
we know $s_0q, s_0x \in E(H), s_0a_0 \not\in E(H)$. Since $(a_0,q)(a_0,s_0), (a_0,s_0)(a_0,q),$ $(a_0,s_0)(a_0,x), (a_0,x)(a_0,s_0) \in E(H^+)$, 
we conclude that $(a_0,x)$ is also invertible. 

This means that $a_0$ is a weak anchor of all residual components; we will call it a {\em special weak anchor}.

{\bf Finally, $a_0$ is adjacent to all vertices of the clique $X$} (including itself as we have all loops). Thus the only difference from being 
a true anchor of a component is that this special weak anchor $a_0$ lies in the clique $X$ and not in another component of $U(H)-X$. On 
the other hand, $a_0$ is still adjacent in $U(H)$ to all vertices of the clique $X$ (including itself) and, moreover, is common to all residual 
components. We now verify that all steps made for the first clique cutset using true anchors can still be performed using only this special 
weak anchor $a_0$.

We begin by noting that Lemma \ref{newway} remains valid for our clique cutset $X$. So the residual components $C$ also have 
conservative commutative polymorphisms $f_C$ absorbing the directional boundaries, which are nested by inclusion. In fact, the
directional boundaries in the old components are the same for $X$ as for $S$, since the vertices of $D$ have no adjacencies in the 
old components. For the residual components the boundaries of vertices $s \in S$ are restrictions of the boundaries of $s$ in $A$ and
hence are also nested. 

Domination applied to the old components remains the same, so {\bf the old components remain comparable}. Also, each residual 
component of $U(H)-X$ is a component of $U(A)-D$ and hence dominates any old component, which is a component of $U(H)-S$. 
This follows from Lemma \ref{tri}. Finally, we show that two residual components must also be comparable by domination. Otherwise,
suppose $R_1, R_2$ are residual components not comparable by domination, and choose vertices $p_1, p_2$ in $R_1, R_2$ respectively
which have all adjacencies in $X$ that any other vertex in $R_1, R_2$, respectively. In other words, if $xr \in E(H)$ for any $x \in X, r \in R_i$,
then $xp_i \in E(H)$, and similarly for $rx \in E(H)$. (Since the directional boundaries are nested, such vertices exist.) Then there would be 
a DAT with base triple $a_0, p_1, p_2$ and the following walks. Since $R_1$ does not dominate $R_2$, there is a vertex $s \in X$ with (say)
$sp_2 \in E(H), sy_1 \not\in E(H), y_1 \in R_1$. Thus to separate $p_1$ we use a walk from $p_1$ to $y_1$ while holding $p_2$ and $a_0$ 
fixed, and then hold the separating walk at $y_1$ while $p_2$ moves to $s$ and then $a_0$. The third walk stays fixed at $a_0$. To 
separate $p_2$ we proceed similarly, producing a vertex $y_2$. The tips $(y_i,a_0)$ are invertible because $a_0$ is a weak anchor of
all residual components. To separate $a_0$, we note that since $a_0 \in L, p_1, p_2 \in R$, we have $s_0p_1, s_0p_2 \in E(H)$ while 
$s_0a_0 \not\in E(H)$, allowing two walks of length one separating $a_0$ by staying at $a_0$ while $p_1, p_2$ meet at $s_0$, i.e.,
walks $a_0a_0, p_1s_0, p_2s_0$. The tip pair $(a,s_0)$ is invertible because of the walk $(a_0,q)(a_0,s_0)(a_0,q)$ and the fact that
$(a_0,q)$ is invertible since $A, Z$ are linked.

We have derived above an analogue of Theorem \ref{part} for the second partition, as follows.

\begin{theorem}\label{part2}
If $H$ is a minimum counterexample, and there is a pair of components $A, B$ of $U(H)-S$ not comparable by domination,
then there is a clique cutset $X$ containing $S$ such that any two components of $U(H)-X$ are comparable by domination.

Moreover, there is a special weak anchor $a_0 \in X$ of all residual components, which is adjacent in $U(H)$ to all vertices of 
$X$ (including itself) and non-adjacent to all vertices of $U(H)-X$.

Finally, each component $C$ of $U(H)-X$ admits a conservative commutative polymorphism $f_C$ that absorbs all directional
boundaries of $X$.
\end{theorem}

We now quickly revisit the remaining proof for the first clique cutset $S$ with true anchors, and modify it as appropriate for the second 
clique cutset $X$ with the special weak anchor $a_0$. The proof largely repeats the same arguments but it is included for completeness. 
The reader can quickly scan it and focus mostly on the final step of extending $g$ to $f$, where the differences are most significant.

We first show that the canonical polymorphism $F$ selects $a_0$ for all non-invertible pairs $(a_0,x), x \not\in X$. This will play a role
analogous to Lemma \ref{below} for the first clique cutset.

\begin{lemma}\label{belower}
The canonical polymorphism $F$ has $F(x,y)=F(y,x)=x$ for any non-invertible pair $(x,y)$ with $x \in X, y \not\in X$.
\end{lemma}

\begin{proof}
We will prove that $F(a_0,y)=F(y,a_0)=a_0$ for any $y \not\in X$ such that $(a_0,y)$ is non-invertible. Since $(a_0,y)$ is invertible if $y$ is in 
a residual component, we may assume $y$ is in an old component $C$. Then $A, C$ are either linked so $(a_0,y)$ is also invertible, 
or $A$ wins over $C$ (because $A \in \mathcal M$ by the remarks preceding Lemma \ref{dva}, and hence loses to no component). 
However, if $A$ wins over $C$, then $F(a_0,y)=F(y,a_0)=a_0$ by definition.

Now for any other $x \in X$ we have $(a_0,y)(x,y) \in E(H^+)$ and hence if $(a_0,y)$ is non-invertible we obtain $F(x,y)=x$. This also means 
that $(x,y)$ is non-invertible, as $F$ chooses the second coordinate on invertible pairs. Since $(x,y)$ is non-invertible, $F$ is 
commutative on $(x,y)$, whence $F(y,x)=x$ also.

On the other hand, if $(a_0,y)$ is invertible and $(x,y)$ is non-invertible then we must have $F(x,y)=x$ because $F(x,y)=y$ would 
mean $F(y,x)=y$, and since $(y,x)(y,a_0) \in E(H^+)$ we would also have $F(y,a_0)=y$ which is not the case.
\end{proof}

We now once more combine the conservative commutative polymorphisms $f_C$, over all components $C$ of $U(H)-X$,
into a global conservative commutative polymorphism $f$ on $H$.

The first step is again to define a polymorphism $g$ on $H - X$. We do this part as before, letting $g(x,y)=f_C(x,y)$ for 
$x, y$ in the same component $C$ of $U(H)-X$, and $g(x,y)=g(y,x)=x$ if $C$ dominates $E$ ($x \in C, y \in E$).
(If each dominates the other, we use the same tie convention as before.) Againe, it is easy to check that $g$ is a 
polymorphism, and a proof similar to what was done before shows that it also absorbs the new directional boundaries. 

The differences to what was done earlier come in the proof of the proposition.

\begin{proposition}\label{runer}
There exists a conservative commutative polymorphism $f$ of $H$ extending the polymorphism $g$.
\end{proposition}

\begin{proof}
We extend $g$ to all pairs of vertices in $H$ as follows.
We let $f(x,y)=g(x,y)$ for pairs $x, y \not\in X$. For pairs $x \in X, y \not\in X$, we define $f(x,y)=f(y,x)=x$. 
Finally, for pairs $x, y \in X$ we define $f(x,y)$ to be $F(x,y)$ if $x, y$ is non-invertible, and for invertible pairs $x, y \in X$ 
we define $f(x,y)$ to be the vertex with the larger out-neighbourhood in $X$. (We may again have to later revise this part, and 
use in-neighbourhoods instead of out-neighbourhoods.)

Now we again consider $(x,y)$ and $(x',y')$ such that $xx', yy' \in E(H)$, and proceed to prove that $f(x,y)f(x',y') \in E(H)$.
The first few cases on the proof of Proposition \ref{run} still apply nearly verbatim, using Lemma \ref{belower} in place of
Lemma \ref{below}, and replacing Lemma \ref{gap} by the following version.

\begin{lemma}\label{gaper}
If $st \in E(H)$ but $ts \not\in E(H)$ with $s, t \in X$ then there is no edge from $H-X$ to $s$ or there is no edge from $t$ 
to $H-X$.
\end{lemma}

\begin{proof}
The proof follows the steps of the proof of Lemma \ref{gap} up to the point where we have derived the existence of a triangle
$rst$ in which $st$ is a single edge and invertible pair and $tr$ and $rs$ are double edges. Now we proceed differently, since
we don't have anchors. Recall that $r=u$ or $r=v$ (since $g$ is conservative), and the pairs $(u,t), (v,s)$ are invertible. This 
implies that $(a_0,r)$ is invertible as well, where $a_0$ is the special weak anchor. Indeed, if $r=u$ and $(a_0,u)$ were non-invertible, 
then $F(a_0,u)=a_0$ and $(a_0,u)(t,u) \in E(H^+)$ would contradict $F(t,u)=u$ (which follows from invertibility of $(t,u)$). Now we 
obtain a valid copy of $O$ or $I$ or $D$ from Lemma \ref{small}, as in Lemma \ref{gap}. If $r=v$ use the invertible pair $(s,v)$
and the edge $(a_0,v)(s,v)$ in exactly the same way.
\end{proof}

This covers all the cases with the exception of the final case $x, x', y' \in X$ and $y \not\in X$. Problems again occur only when 
$f(x,y)=x, f(x',y')=y'$ and $xy' \not\in E(H)$ . 

We again analyze how this situation can occur. As before, the only problematic case is when both $x, y$ and $x', y'$ are invertible. 
Then we have the edges $(x,y)(x,y'), (x,y')(x',y') \in E(H^+)$ and all three pairs $(x,y), (x,y'), (x',y')$ are in the same self-coupled 
component. There is again a single edge $y'x \in E(H)$, as $X$ is semi-complete and $xy' \not\in E(H)$.

If this problematic situation occurs (there are vertices $x, x', y' \in X, y \not\in X$, the pairs $(x,y)$, $(x,y')$, $(x',y')$ are invertible,
$y'x$ is a single edge, and $xx', yy' \in E(H)$), we redefine $f$ using in-neighbourhoods. Going through the above proof again with 
this definition, we again arrive at the complementary problematic situation where there are vertices $a, a', b' \in X, b \not\in X$, $ab'$ 
is a single edge, $(a,b'), (a',b'), (a,b)$ are invertible pairs, and $a'a, b'b \in E(H)$. Both these situations again cannot occur. However,
in this case (without anchors), the proof is slightly more involved.

\begin{lemma}\label{conflicter}
If there are vertices $x, x', y' \in X, y \not\in X$ such that $xx', yy', y'x \in E(H), xy' \not\in E(H)$, and the pairs $(x,y), (x,y')$ are 
invertible, then there do not exist vertices $a, a', b' \in X, b \not\in X$ such that $a'a, b'b \in E(H), b'a \not\in E(H)$, and the pairs 
$(a,b), (a,b')$ are invertible.
\end{lemma}

\begin{proof}
Suppose that $x, x', y' \in X, y \not\in X$, $xx', yy', y'x \in E(H), xy' \not\in E(H)$, and the pairs $(x,y), (x,y')$ are invertible. Lemma 
\ref{gaper} implies that there is no edge $xz, z \not\in X$. Let $q \not\in X$ be a vertex that lies in all non-empty directional boundaries. 
We have again $qy' \in E(H)$, because $yy' \in E(H)$. We now choose a vertex $z$ to act as the anchor did in the proof of 
Lemma \ref{conflict}.

If $x$ has no neighbours in $U(H)-X$, we set $z=x$. It is easy to see by arguments similar to those in Lemma \ref{conflict} that 
$y'z$ is a single edge and both pairs $(y',z)$ and $(z,q)$ are invertible. 

On the other hand, if $x$ has neighbours in $U(H)-X$, Lemma \ref{gaper} implies it is an edge into $x$ and hence we also have 
$qx \in E(H)$, in addition to $qy' \in E(H)$ derived above. We now show that $y'a_0$ is a single edge. Indeed $X$ is a clique so 
some edge between them exists; however, if $a_0y'$ was an edge we would either get a valid copy of $T$ or $R$ on $a_0, x, y'$ 
(if $a_0x \not\in E(H)$) or a valid copy of $O$ on vertices $q, a_0, y', x$ (if $a_0x \in E(H)$). Thus in this case we will set $z=a_0$
and still have $y'z$ a single edge. We now show that both pairs $(y',z)$ and $(z,q)$ invertible. By assumption, $(x,y)$ is invertible,
so $F(x,y)=y$; however, $(z,y)(x,y) \in E(H^+)$ so $F(z,y)=y$, whence $(z,y)$ is invertible. Finally, $(z,y), (z,y'), (z,q)$ all lie in the 
same strong component because of the edges $(z,y)(z,y'), (z,y')(z,y) \in E(H^+)$ and $(z,y')(z,q), (z,q)(z,y') \in E(H^+)$, so all 
are invertible.

Therefore we have in both cases a vertex $z \in X$ non-adjacent to $U(H)-X$ such that $y'z$ is a single edge and both pairs $(y',z)$ 
and $(z,q)$ are invertible. Applying this logic to the vertices $a, a', b, b'$ (and reversing all edge directions) we conclude that there is 
a vertex $z' \in X$ non-adjacent to $U(H)-X$ such that $z'b'$ is a single edge and both pairs $(z',b')$ and $(z',q)$ are invertible.

Suppose first that $z=z'$. Then $y'b' \in E(H)$ must be a single edge (and hence $y' \neq b'$), else we have a valid copy of $T$ 
or $R$ on $z, y', b'$. However, this contradicts Lemma \ref{gaper} since $b'b, yy' \in E(H)$.

If $z \neq z'$ we may assume that $b'z, z'y \in E(H)$. Indeed, if not then the argument is similar to the last paragraph: if $b'z \not\in E(H)$ 
then $zb'$ is a single edge and the absence of valid $T, R$ implies that $y'b'$ is a single edge contradicting Lemma \ref{gaper} again. If 
$z'y' \not\in E(H)$ then apply the same argument to $z', b' y'$. In the remaining case that $b'z, z'y \in E(H)$ we obtain a DAT with base 
$q, z, z'$ with separating walks of length one for $q$ and two for separating $z$ and $z'$ (using $y'$ and $b'$ as intermediate vertices).
The walks are $qq,zz,z'z$ and $zzz,qqq,zy'q$ and $z'z'z',qqq,zb'q$, and the tips $(q,z), (z,q), (z',q)$ are easily seen to be invertible.
\end{proof}

In conclusion, we have constructed a conservative commutative polymorphism of $H$ in all cases, in contradiction to the fact that $H$ 
has an invertible pair. This proves Proposition \ref{runer} and completes the proof of Theorem \ref{main}.
\end{proof}

\section{Remarks and conclusions}

A digraph has a conservative majority polymorphism if and only if it has no permutable triple \cite{phar}, and has a min ordering
(and a conservative commutative polymorphism) if and only if it has no invertible pair \cite{adjENDM}. (A {\em permutable triple} 
is defined the same way as a DAT, except it is not required that all tip pairs are invertible.) Gathering all these known facts, we 
summarize the characterizations of adjusted interval graphs as follows.

\begin{theorem}\label{all}
Let $H$ a reflexive digraph. Then the following are equivalent:

\begin{itemize}
\item $H$ is an adjusted interval digraph
\item $H$ has no invertible pair
\item $H$ has no permutable triple
\item $H$ has no DAT
\item $H$ admits a conservative majority polymorphism
\item $H$ admits a conservative semi-lattice polymorphism
\item $H$ admits a min ordering
\item $H$ admits a conservative commutative polymorphism
\end{itemize}
\end{theorem}

We now add one more characterization of adjusted interval digraphs which can be viewed as a direct analogue of the consecutive 
cliques property of interval graphs (or the consecutive ones property of their vertex-clique incidence matrices) \cite{booth,fg}. The digraph 
equivalent of a clique will be the following. An {\em orb} in a reflexive digraph $H$ is a pair $C, B$ where $C$ is a semi-complete 
subgraph and $B$ a complete symmetric subgraph of $C$.

\begin{theorem}
A reflexive digraph $H$ is an adjusted interval digraph if and only if there is an enumeration $C_1, B_1, C_2, B_2, \dots, C_n, B_n$ 
of its orbs such that each maximal semi-complete subgraph and each maximal complete symmetric subgraph is one of 
the $C_i$ or $B_i$ respectively, and the following consecutiveness properties hold:
 \begin{itemize}
 \item
 for each vertex $v$ of $H$ there is a subscript $i_v$ such that $v$ occurs for the first time in $B_{i_v}$ (and $C_{i_v}$).
 \item
 each vertex $v$ of $H$ occurs in a consecutive sequence of $C_j$ and of $B_j$
 \item
 two vertices have an edge joining them in $H$ if and only if they belong to a common $C_j$ and a double edge if and only if they
 belong to a common $B_j$
 \item
 if $u, v$ do lie in a common $C_i$ but in no common $B_j$ then the single edge between $u$ and $v$ is from $u$ to $v$ if
 and only if $i_u < i_v$.
 \end{itemize}
\end{theorem}

This follows from the enumeration of vertices described in Corollary 2.3 of \cite{adj}.

For a proof of the dichotomy Corollary \ref{dich}, it is known that any of the polymorphisms in the last four bullets of Theorem \ref{all} implies 
a polynomial time algorithm \cite{fv,buljeav}. There are two existing proofs of the fact that a DAT in $H$ implies that the list homomorphism 
problem for $H$ is NP-complete \cite{adjENDM,phar}. The former reference uses the classification of complexity of conservative CSPs 
\cite{bula}, and the latter one uses complex constructions of gadgets called choosers. We offer a simpler direct proof. 

The proof uses the following lemma.

\begin{lemma}\label{aux}
Each self-coupled strong component of $H^+$ contains an edge $(p,q)(r,s)$ such that $pr, qs, qr \in E(H)$ but $ps \not\in E(H)$ or
$rp, sq, rq \in E(H)$ but $sp \not\in E(H)$.
\end{lemma}

Note that the edge $(p,q)(r,s)$ could be a loop, $(p,q)=(r,s)$.

\begin{proof}
Suppose $C$ is a self-coupled strong component without such an edge. Then all pairs $(x,y)$ in $C$ have $x$ and $y$ non-adjacent
in $U(H)$. Indeed, a single edge $xy$ or $yx$ would give a loop $(x,y)(x,y)$. So suppose $xy, yx$ is a double edge in $H$. Since $x, y$ is
an invertible pair, there is a walk in $C$ from $(x,y)$ to $(y,x)$, that starts with an edge $(x,y)(u,v)$. Then there is an edge $(x,y)(x,v)$
which satisfies the condition.

Let $S$ be the set of vertices of $H$ that occur in pairs of $C$, or equivalently that occur as the first coordinate of pairs in $C$.
(Since $C$ is self-coupled any vertex that appears in the second coordinate also appears as a first.) Hence $S$ induces a connected
subgraph of $U(H)$. Now we choose a pair $(a,b) \in C$ that minimizes the undirected distance from $a$ to $b$ in $S$. This minimum
is at least two as proved above. In fact it must be exactly two, else the first vertex $c$ of a shortest $a, b$-path in $U(S)$ would yield another
invertible pair $(a,c)$ in $C$ with $a, c$ non-adjacent in $U(H)$ and a shorter distance between the coordinates. Therefore $a$ and $b$
have distance two, and have a common neighbour $c$ in $U(H) \cap S$. Let $M$ be the closed neighbourhood of $c$ in $U(H)$. Since $c$
appears as a first coordinate somewhere in $C$, there is a walk in $C$ from $(a,b)$ to some $(c,d)$. Thus $c$ and $d$ are non-adjacent
in $U(S)$ and therefore the walk, which starts with a pair $(a,b)$ having $a, b \in M$, ends with a pair $(c,d)$ having $d \not\in M$. Let $(x,y)$
be the first vertex on this walk with not both $x, y$ in $M$. Note that we may assume that each edge of the walk moves only one coordinate, 
since any $(u,v)(w,z)$ may be
split into $(u,v)(u,z), (u,z)(w,z)$. By symmetry, we may assume that $(x,y')(x,y)$ is the first edge out of the set of pairs $M \times M$; then
$x, y' \in M$. Since $(x,y') \in C$ the vertices $x$ and $y'$ are not adjacent in $U(H)$. Since both belong the closed neighbourhood of $c$,
neither can be equal to $c$ and so both are adjacent to $c$ in $U(H)$. This implies $(c,y)(x,y), (x,y)(c,y)$ are edges of $H^+$ and  $(c,y) \in C$.
Finally the path $(x,y')(c,y')(c,y)$ begins and ends in $C$, whence $(c,y') \in C$. This contradicts the fact that $c$ and $y'$ are adjacent.
This final contradiction proves the lemma.
\end{proof}

We are now ready to prove the NP-completeness for $H$ with a DAT.

\begin{theorem}\label{newdich}
If a reflexive digraph $H$ has a DAT, then the list homomorphism problem to $H$ is NP-complete.
\end{theorem}

\begin{proof}
We reduce from the NP-complete problem one-in-three SAT without negated variables, by a gadget construction based on $H^3$. 
Let $a, b, c$ be the base triple of a DAT on $H$. The target graph is $H$. For each instance $\Pi$ of the SAT problem on elements 
of a set $S$ we construct an instance $G_{\Pi}$ consisting of vertices corresponding to $S$, plus a separate copy of the gadget $H^3$
for each clause of $\Pi$, identifying the three variables of the clause with the vertices $(a,a,b), (a,b,a), (b,a,a)$ of the gadget respectively.
These three vertices will be called {\em terminals} of the gadget.
The lists of the vertices of $G_{\Pi}$ corresponding to $S$ are all $\{a, b\}$; the lists of the copies of $H^3$ are identical to their names. 
i.e., the vertex $(x,y,z)$ of $H^3$ obtains the list $\{x, y, z\}$.This forces a list homomorphism to $H$ on the subgraph $H^3$ of $G$ to 
be is a conservative polymorphism, and a list homomorphism selecting the majority variable of any triple with repeated vertices a majority 
polymorphism. 

Then an instance $\Pi$ is satisfiable if and only if the graph $G_{\Pi}$ admits a list homomorphism to $H$. 

If $f$ is a list homomorphism, we assign the value of a variable corresponding to the vertex $x$ to be $0$ if $f(x)=a$ and to be $1$ if $f(x)=b$. 
This assigns at least one $1$ to the variables of each clause, because otherwise the copy of the gadget corresponding to the variables with
values $0, 0, 0$ would have a conservative polymorphism such that $f(a,a,b)=f(a,b,a)=f(b,a,a)=a$. Such a polymorphism would have the value
of $f(a,b,c)$ equal to $a, b,$ or $c$. However all three are impossible: for example if $f(a,b,c)=a$ then following the walks separating $a$ in 
the DAT on $a, b, c$ shows that we must also have $f(s,t,t)=s$ for the tip $(s,t)$. Since $(s,t)$ and $(b,a)$ are both in the same self-coupled
component, there is a directed path from $(s,t)$ to $(b,a)$ in $H^+$ and following it we conclude that we also have $f(b,a,a)=b$, contradiction. 
(If $f(a,b,c)$ is $b$ or $c$, use instead the walks separating $b$ or $c$ respectively.) 

Moreover, the assignment cannot have more than one $1$ on the three variables of a clause. Otherwise assume for example that 
$f(a,a,b)=f(a,b,a)=b$. Recall from \cite{adj} that all pairs of base points and tips of a DAT lie in one self-coupled strong component $C$
of $H^+$. We apply Lemma \ref{aux} to this component $C$. By symmetry it suffices to consider the case when $C$ has an edge $(p,q)(r,s)$ 
such that $pr, qs, qr \in E(H)$ but $ps \not\in E(H)$. Since $(a,b)$ and $(q,p)$ are both in $C$, there is a path from $(a,b)$ to $(q,p)$ in $C$
and following the pairs in this path we conclude that since $f(a,a,b)=b$ we must also have $f(q,q,p)=p$. Similarly, we derive $f(r,s,r)=s$ from 
$f(a,b,a)=b$. However, $(q,r), (q,s), (p,r)$ are edges of $H^+$, so $f(q,q,p)f(r,s,r)=ps$ should be an edge of $H$, which is a contradiction.
Therefore the list homomorphism yielded a satisfying assignment.

Conversely, if we have a truth assignment on the elements of $S$ satisfying $\Pi$, we define a homomorphism of $G_{\Pi}$ to $H$ using 
the same correspondence ($f(x)=a$ if $x=0$ and $f(x)=b$ if $x=1$). To extend this mapping into the copies of the gadget $H^3$ we note
that each assignment of values to the terminals that satisfies exactly one of the conditions $f(a,a,b)=b, f(a,b,a)=b, f(b,a,a)=b$ can be obtained 
by a projection polymorphism. (The first projection assigns the values of the first coordinate and hence $f(a,a,b)=a, f(a,b,a)=a, f(b,a,a)=b$,
and similarly for the second and third projection.)
\end{proof}

{\bf Declaration of AI use.} The proofs were found by GPT-6.1 SOL Ultra, with prompts from the author. The author then simplified and 
streamlined the proofs and their presentation. This version was entirely written by the author; any remaining errors or inconsistencies 
are the sole responsibility of the author.


\begin{thebibliography}{999}

\bibitem{booth}
K. S. Booth and G. S. Lueker,
Testing for the consecutive ones property, interval graphs, and graph planarity using PQ-tree algorithms,
		{\em J. Computer and System Sci.} 13 (1976) 335--379.

\bibitem{buljeav}
A. Bulatov, P. Jeavons, and A. Krokhin,
Classifying the complexity of constraints using finite algebras, 
		{\em SIAM J. Computing} 34 (2005) 720--742.
		
\bibitem{bula} A. Bulatov, 
Tractable conservative constraint satisfaction problems,
{\em 18th IEEE SOLCS} (2003) pp. 321--330.


\bibitem{corneil}
D. G. Corneil, S. Olariu, and L. Stewart,
The LBFS structure and recognition of interval graphs,
		{\em SIAM J. Discrete Math.} 23 (2009) 1905--1953.
		
\bibitem{dirac}
G.A. Dirac,
On rigid circuit graphs,
{\em Abh. Math. Sem. Univ. Hamburg} 25 (1961) 71--76.

\bibitem{fh}
T. Feder and P. Hell,
List homomorphisms to reflexive graphs,
		{\em J. Combinatorial Theory B} 72 (1998) 236--250.

\bibitem{fhh}
T. Feder, P. Hell, and J. Huang,
List homomorphisms and circular arc graphs,
		{\em Combinatorica} 19 (1999) 487--505.

\bibitem{fhh2}
T. Feder, P. Hell, and J. Huang,
Bi-arc graphs and the complexity of list homomorphisms,
		{\em J. Graph Theory} 42 (2003) 61--80.
		
\bibitem{adjENDM}
T. Feder, P. Hell, J. Huang, and A. Rafiey, 
Adjusted interval digraphs, 
{\em Electronic Notes in Discrete Math.}
32 (2009) 83--91.

\bibitem{adj} 
T. Feder, P. Hell, J. Huang, and A. Rafiey. 
Interval graphs, adjusted interval digraphs, and reflexive list homomorphisms,
		{\em Discrete Applied Mathematics} 160 (2012) 697--707.
		
\bibitem{fv}
T. Feder and M. Y. Vardi, 
The computational structure of monotone monadic SNP and constraint satisfaction: 
a study through Datalog and group theory, 
{\em SIAM J. Comput.} 28 (1998) 57--104.
	
\bibitem{fg}
D. R. Fulkerson, and O. A. Gross. 
Incidence matrices and interval graphs,
		{\em Pacific J. Math.} 15 (1965) 835--855.

\bibitem{gol}
M. C. Golumbic. 
{\bf Algorithmic Graph Theory and Perfect Graphs},
Academic Press, New York (1980).

\bibitem{habib}
M. Habib, R. McConnell, C. Paul, and L. Viennot,
Lex-BFS and partition refinement, with applications to transitive orientation,
interval graph recognition and consecutive ones testing,
{\em Theoretical Computer Science} 234 (2000) 59--84.

\bibitem{phar}
P. Hell and A. Rafiey,
The dichotomy of list homomorphisms for digraphs,
SODA 2011. (Cf, also arXiv:1004.2908v2)

\bibitem{lb}
C. G. Lekkerkerker and J. C. Boland,
Representation of a finite graph by a set of intervals on the real line,
{\em Fundamenta Math.} 51 (1962) 45--64.

\bibitem{terry}
T.A. McKee and F.R. McMorris,
{\bf Topics in Intersection Graph Theory}, 
SIAM Monographs on Discrete Mathematics and Applications, 1999.

\bibitem{ueno}
A. M. Shresta, S. Tayu, S. Ueno,
On two-directional orthogonal ray graphs,
{\em Proceedings of 2010 IEEE International Symposium on Circuits and Systems}, pp 1807--1810.

\bibitem{sen-west}
M. Sen, S. Das, A. B. Roy, and D. B. West,
Interval digraphs: an analogue of interval graphs, 
{\em J. Graph Theory} 13 (1989) 581--592.
\end{thebibliography}
\end{document}